\documentclass[12pt,reqno]{amsart}

\usepackage{mathtools,amssymb,amsthm}
\usepackage{bm}
\usepackage{empheq, esint}

\usepackage[a4paper,margin=2.5cm]{geometry}
\usepackage{xcolor}

\usepackage{graphicx}
\usepackage{subcaption}

\usepackage[english]{babel}
\usepackage{csquotes}
\usepackage[backref,hidelinks]{hyperref}
\newtheorem{theorem}{Theorem}[section]
\newtheorem{lemma}[theorem]{Lemma}
\newtheorem{corollary}[theorem]{Corollary}
\newtheorem{proposition}[theorem]{Proposition}
\newtheorem*{openproblem}{Open Problem}
\newtheorem*{conjecture}{Conjecture}

\theoremstyle{definition}

\theoremstyle{remark}

\numberwithin{equation}{section}
\mathtoolsset{showonlyrefs=true,showmanualtags=true}

\newcommand{\RR}{\ensuremath{\mathbb{R}}}

\DeclareMathOperator{\sgn}{sgn}

\DeclareMathOperator{\loc}{loc}

\newcommand{\md}{\mathrm{\,d}}

\newcommand{\sub}{\subseteq}
\newcommand{\Sub}{\Subset}

\newcommand{\xqedhere}[2]{\rlap{\hbox to#1{\hfil\llap{\ensuremath{#2}}}}}

\title[Energy bounds for Moser--Trudinger critical points]{Energy bounds for positive Moser--Trudinger critical points on balls}
\author[Hongtao Hu]{Hongtao Hu }
\address{Department of Mathematical Sciences, Tsinghua University, Beijing 100084, China}
\email{\href{mailto:huht23@mails.tsinghua.edu.cn}{\texttt{huht23@mails.tsinghua.edu.cn}}}

\author[Qiaoran Wu]{Qiaoran Wu }
\address{Department of Mathematical Sciences, Tsinghua University, Beijing 100084, China}
\email{\href{mailto:wuqr24@mails.tsinghua.edu.cn}{\texttt{wuqr24@mails.tsinghua.edu.cn}}}

\author[Wenming Zou]{Wenming Zou }
\address{Department of Mathematical Sciences, Tsinghua University, Beijing 100084, China}
\email{\href{mailto:zou-wm@mail.tsinghua.edu.cn}{\texttt{zou-wm@mail.tsinghua.edu.cn}}}

\hypersetup{pdftitle={Energy bounds for positive Moser--Trudinger critical points on balls},
  pdfsubject={Positive constrained critical points of the Moser--Trudinger functional},
  pdfkeywords={Moser--Trudinger functional, N-Laplacian, Dirichlet energy, blow-up}}
\subjclass[2020]{35J92, 35B44, 46E35}
\keywords{Moser--Trudinger functional, $N$-Laplacian, blow-up, Dirichlet energy, radial shooting}

\newcommand{\B}{B_1(0)}
\newcommand{\SN}{\sigma_{N-1}}
\newcommand{\En}{\mathcal D}
\newcommand{\F}{\mathcal E}

\begin{document}

\begin{abstract}
We study positive critical points of the Moser–Trudinger functional on the Euclidean ball of dimension $N\geq3$ at prescribed Dirichlet energy. By radial shooting, we parametrize the positive solutions by their central values. We estimate the energy by expanding the rescaled profiles and computing the nonlinear integral over three radial regions. We determine the decay rate and the explicit positive coefficient of the Dirichlet energy as the central value tends to infinity. These results extend the energy threshold and compactness theorems of Malchiodi and Martinazzi (2014) from the disk to higher-dimensional balls, and resolve the Open Problem 4 of Mancini and Martinazzi (2017).
 In particular, we prove that positive critical points exist on higher-dimensional balls at energies just above the critical level, extending the existence result for the disk obtained by Struwe in 1988. We also study the perturbed functionals. As a consequence, we establish a class of perturbed Moser–Trudinger inequalities and investigate the existence of their extremal functions.

\end{abstract}

\maketitle
{\footnotesize\tableofcontents}

\section{Introduction}
 Let $\Omega$ be a smooth bounded domain in $\mathbb{R}^N(N\geq2)$ and let $W_0^{1,p}(\Omega)$ denote the Sobolev space. The Sobolev inequality reveals the embedding relations: $W_0^{1,p}(\Omega)\hookrightarrow L^{p^\star}(\Omega)$ for $p\in[1,N)$ and $p^\star\coloneqq Np/(N-p)$. However, in the critical case where $p=N$, the inclusion $W_0^{1,N}(\Omega)\subset L^{\infty}(\Omega)$ fails. It was proved in Yudovi{\v{c}}~\cite{judovivc1961some}, Peetre~\cite{peetre1966espaces}, Poho{\v{z}}aev~\cite{pohozaev1964sobolev} and Trudinger~\cite{Trudinger} that there exists some constant $\alpha>0$ such that $W_0^{1,N}(\Omega)$ is continuously embedded into $L_{\varphi}(\Omega)$, where $L_{\varphi}(\Omega)$ denotes the Orlicz space associated with the function $\varphi(x)=\left[\exp\left(\alpha\vert x\vert^{\frac{N}{N-1}}\right)-1\right]$. In 1971, Moser determined the optimal value of $\alpha$ in the function $\varphi$ in \cite{Moser}:
\begin{equation}\label{eq:moser}
C_{\mathrm{MT}}(\alpha):=\sup_{\|v\|_{W_0^{1,N}(\B)}\leq1}\int_{\B}e^{\alpha|v|^{\frac{N}{N-1}}}\md x<+\infty\quad \text{for }\alpha\leq \alpha_N:=N\SN^{1/(N-1)}.
\end{equation}
Here $\SN:=|\mathbb S^{N-1}|$ and the supremum becomes infinite when $\alpha>\alpha_N$. By a standard direct-method argument and the Sobolev compact embedding, there exists a maximizer for $C_{\rm MT}(\alpha)$ when $\alpha<\alpha_N$. In the critical case $\alpha=\alpha_N$, concentration phenomena may cause a loss of compactness (Lions~\cite[Theorem~I.6]{Lions}). Nevertheless, several attainment results have been obtained: on balls by Carleson and Chang~\cite{CC}; on planar domains containing a disk of sufficiently large relative area by Struwe~\cite[Corollary~1.6]{Struwe}; on general bounded planar domains by Flucher~\cite[Corollary~7]{Flucher}; and in higher dimensions by Lin~\cite[Theorem~1]{Lin} and Csat\'o, Nguyen and Roy~\cite{CRN}.

The study of the extremal functions is closely related to the critical points of functionals. Throughout this paper, we consistently use the following notation:
\begin{equation}\label{eq:def of E and D}
\begin{aligned}
\F(u)&\coloneqq\int_{\B}(e^{|u|^{\frac{N}{N-1}}}-1)\md x,&\quad
\En(u)&\coloneqq\int_{\B}|\nabla u|^N\md x\,,\\
\Lambda_N&\coloneqq\alpha_N^{N-1}=N^{N-1}\SN,&\quad {\mathcal{M}}_\Lambda&\coloneqq\{u\in W_0^{1,N}(\B):\En(u)=\Lambda\}.
\end{aligned}
\end{equation}
Since $\En(\alpha^{\frac{N-1}{N}}v)=\alpha^{N-1}\En(v)$, it follows that $\sup_{\mathcal M_\Lambda}\F<\infty$ for $0<\Lambda\leq\Lambda_N$ and $\sup_{\mathcal M_\Lambda}\F=\infty$ for $\Lambda>\Lambda_N$.
We know that $\sup_{\mathcal M_\Lambda}\F$ is attained for every $0<\Lambda<\Lambda_N$.
For $\alpha>\alpha_N$, that is, $\Lambda>\Lambda_N$, we study positive constrained critical points rather than maximizers. A positive critical point $u$ of $\F$ on $\mathcal M_\Lambda$ satisfies, after absorbing positive constants into the Lagrange multiplier,
\begin{equation}\label{eq:PDE}
-\Delta_Nu=\lambda u^{\frac{1}{N-1}}e^{u^\frac{N}{N-1}}\quad\text{in }\B\,,\qquad
u>0\quad\text{in }\B\,,\qquad u=0\quad\text{on }\partial\B\,,
\end{equation}
where $\lambda>0$; its positivity follows by testing the equation with $u$. In this paper, we study both the prescribed energy~$\Lambda$ and the prescribed multiplier~$\lambda$.

\subsection{\texorpdfstring{Planar critical points}{Planar critical points}}
  In the planar case $N=2$, we have $\Lambda_N=4\pi$. For a domain $\Omega$ satisfying
\begin{equation*}
\sup_{\substack{v\in H^1_0(\Omega)\\\|\nabla v\|_{L^2(\Omega)}=1}}
\frac{1}{|\Omega|}\int_\Omega e^{4\pi v^2}\md x>1+e\,,
\end{equation*}
Struwe showed~\cite[Theorems~1.7 and~1.8]{Struwe} that, for some $\varepsilon>0$, there is a local maximizer at every $\Lambda\in(4\pi,4\pi+\varepsilon)$ and a second critical point of saddle type at almost every such $\Lambda$. The disk satisfies the condition by~\cite{CC}. On general smooth bounded domains, Lamm, Robert and Struwe~\cite[Theorem~1.3]{LRS} used energy quantization for a heat flow that preserves the Dirichlet energy. Their argument gives two positive critical points for every $\Lambda$ in some interval of the form $(4\pi,4\pi+\varepsilon)$.

  On the unit disk $D\subset\RR^2$, Malchiodi and Martinazzi~\cite[Theorem~1]{MM} found a threshold $\Lambda^\sharp>4\pi$ above which there are no positive critical points. For every $\Lambda\in(4\pi,\Lambda^\sharp)$, there are at least two positive critical points.
  Their Theorem~2 also describes blow-up on the disk: every sequence of positive solutions with $\|u_k\|_{L^\infty(D)}\to\infty$ has a subsequence concentrating at the origin, with Dirichlet energy converging to $4\pi$. And they do not require a uniform energy bound. Mancini and Martinazzi~\cite[Theorem~1]{ManciniMartinazzi} subsequently obtained a more precise energy estimate:
  \begin{equation}\label{eq:energysign}
  	4\pi+(4\pi+o(1))\mu^{-4}
  	\leq \int_D|\nabla u|^2\md x
  	\leq 4\pi+(6\pi+o(1))\mu^{-4}\,,
  \end{equation}
  where $\mu=\|u\|_{L^\infty(D)}=u(0)\to\infty$. The authors asked the following question:
  \begin{openproblem}
      Can Theorem 1  in~\cite{ManciniMartinazzi} (and its perturbed versions) be extended to the higher-dimensional case?
  \end{openproblem}
  
  When the multiplier $\lambda$ is fixed, Chen, Lu, Xue and Zhu~\cite[Theorem~1.1]{CLXZ} proved that the positive solution on $D$ is unique for every $0<\lambda<\lambda_1(D)$, where $\lambda_1(D)$ is the first Dirichlet eigenvalue on $D$. Moreover, $0<\lambda<\lambda_1(D)$ is the full range in which a positive solution exists. For equations with an added linear term~$a_j u_j$, Yang~\cite[Theorem~1]{YangDisc} estimated the shifted energy~$\|\nabla u_j\|_2^2-a_j\|u_j\|_2^2$ for bounded-energy radial blow-up sequences under the condition~$a_j\to a<\lambda_1(D)$.

  For a general bounded planar domain $\Omega$, consider the problem
      \begin{equation}\label{eq:generaldomain}
      	-\Delta u=\lambda ue^{u^2}\quad\text{in }\Omega\,,\qquad
      	u>0\quad\text{in }\Omega\,,\qquad u=0\quad\text{on }\partial\Omega\,,
      \end{equation}
  Del Pino, Musso and Ruf~\cite[Theorems~1.1--1.3]{DPMR} constructed positive critical points above quantized levels, including two-peak solutions on non-simply connected domains and solutions with arbitrarily many peaks on annuli. Concentrating sequences have also been studied in this setting. Adimurthi and Struwe~\cite{AS} analyzed the one-bubble range, while Druet~\cite{Druet} proved multibump quantization for sequences of bounded energy. For positive solutions with a smooth positive weight, Druet and Thizy~\cite[Theorem~1.2]{DT} showed that each interior concentration point carries energy $4\pi$. If $\Omega$ is a smooth bounded noncontractible domain, Malchiodi, Martinazzi and Thizy~\cite[Theorem~1.1]{MMT} proved that problem~\eqref{eq:generaldomain} has a positive solution at every prescribed energy $\Lambda>0$. They asked whether, for a simply connected domain $\Omega\subset\RR^2$, there exists $\Lambda^\sharp>4\pi$ such that problem~\eqref{eq:generaldomain} has no positive solution for every $\Lambda>\Lambda^\sharp$. Hu, Wu and Zou firstly gave a positive answer by proving that all positive solutions have Dirichlet energy bounded by a constant depending only on $\Omega$~\cite[Theorem~1.1]{HWZ}. Later, Chen, Luo, Peng and Zhong~\cite[Theorem~1.1 and Corollary~1.3]{CLPZ} extended this uniform-bound result to the weighted equation $-\Delta u=p\lambda h(x)u^{p-1}e^{u^p}$, with $1\leq p\leq2$, $\lambda>0$, and $h\in C^2(\overline\Omega)$ positive.

\subsection{\texorpdfstring{The higher-dimensional question}{The higher-dimensional question}}
Now, we turn to the case $N\geq 3$.
On general domains, Adimurthi~\cite{Adimurthi1990} obtained existence under conditions on the nonlinearity. Adimurthi and Yang~\cite{AY} studied multibubble concentration and the associated energy bounds, paralleling the concentration results for planar domains discussed above. On smooth strictly convex domains, Lorca, Ruf and Ubilla~\cite[Theorem~1.1]{LRU} proved uniform $L^\infty$ bounds for nonlinearities satisfying $c e^s\leq f(s)\leq C e^s$ at infinity. 
If $\lambda$ is fixed, Giacomoni, Prashanth and Sreenadh~\cite[Theorem~1.1(i)]{GPS} obtained a multiplicity result for some critical-exponential nonlinearities.
In the ball case, using the shooting method, Adimurthi, Karthik and Giacomoni~\cite[Lemma~2.1]{AKG} established existence, uniqueness and $C^1$ dependence of positive solutions on the initial height. A planar result can be found in \cite{AP}.

It is worth noting that Adimurthi and Yang~\cite{AY} investigated the properties of solutions to the following equation $-\Delta_Nu=\lambda u|u|^{N-2}e^{u^\frac{N}{N-1}}$, while Mancini and
Martinazzi proposed the following conjecture in~\cite{ManciniMartinazzi}:
\begin{conjecture}
   For any blowing-up sequence $\{u_k\}$ of positive radial solutions to the equation $-\Delta_Nu=\lambda u|u|^{N-2}e^{u^\frac{N}{N-1}}$ in $\B$, one has
   \begin{equation*}
       \int_{\B}|\nabla u_k|^N\md x=N^{N-1}\SN+o(1)\qquad\text{as }k\to+\infty.
   \end{equation*}
   Moreover, the sign of the error term $o(1)$ is unknown.
\end{conjecture}

\subsection{\texorpdfstring{Main results}{Main results}}
\subsubsection{\texorpdfstring{Unperturbed equations}{Unperturbed equations}}
  We first describe the range of prescribed energies for which positive critical points exist.
  
\begin{theorem}\label{th:energy}
Let~$N\geq3$. Then there exists a constant~$\Lambda_N^\ddagger>\Lambda_N$, depending only on~$N$, such that
\begin{enumerate}
\item[(i)] For~$0<\Lambda\leq\Lambda_N$ and for~$\Lambda=\Lambda_N^\ddagger$, $\F|_{\mathcal M_\Lambda}$ has at least one positive critical point.
\item[(ii)] For~$\Lambda_N<\Lambda<\Lambda_N^\ddagger$, $\F|_{\mathcal M_\Lambda}$ has at least two distinct positive critical points.
\item[(iii)] For~$\Lambda>\Lambda_N^\ddagger$, $\F|_{\mathcal M_\Lambda}$ has no positive critical point.
\end{enumerate}
\end{theorem}

Theorem~\ref{th:energy} extends Struwe's supercritical existence result in the planar case~\cite{Struwe} and Malchiodi and Martinazzi's existence result on the disk~\cite{MM} to balls in every dimension~$N\geq3$. For~$0<\Lambda<\Lambda_N$, the existence result has been established by the preceding analysis; at~$\Lambda=\Lambda_N$ it is the critical case of Lin~\cite[Theorem~1]{Lin} and Csató, Nguyen and Roy~\cite{CRN}; at $\Lambda=\Lambda_N^{\ddagger}$, the existence follows from Theorem \ref{th:expansion}.

The regularity and symmetry arguments in Section~\ref{sec:shooting}, together with Serra's theorem~\cite[Theorem~1(a)]{Serra}, show that every positive weak solution of~\eqref{eq:PDE} belongs to this shooting family. We write $(\lambda_\mu,U_\mu)$ for the pair with $U_\mu(0)=\mu$. 

Write~$H_j:=\sum_{k=1}^j k^{-1}$ for $j\geq1$ and~$\Gamma(t)=\int_0^\infty s^{t-1}e^{-s}\md s$ for~$t>0$. We obtain the following energy expansion:

\begin{theorem}\label{th:expansion}
Let~$N\geq3$. For each~$\mu>0$ there is exactly one positive weak solution pair $(\lambda_\mu,U_\mu)$ of~\eqref{eq:PDE} with~$U_\mu(0)=\mu$. The map~$\mu\mapsto(\lambda_\mu,U_\mu)$ is continuous into~$\RR\times C^1(\overline{\B})$, and its image is the full positive solution set of~\eqref{eq:PDE}. As~$\mu\to\infty$, we have
\begin{equation}\label{eq:mainexp}
\En(U_\mu)=\Lambda_N+K_N\mu^{-\frac{N^2}{(N-1)^2}}+o\left(\mu^{-\frac{N^2}{(N-1)^2}}\right),\quad
K_N\coloneqq\Lambda_N e^{-H_{N-1}}\Gamma\left(\frac{2N-1}{N-1}\right)>0\,.
\end{equation}
\end{theorem}

By \eqref{eq:energysign}, we know $\En(U_\mu)>4\pi$ for large $\mu$ in the planar case. Mancini and Martinazzi~\cite[Open Problem~4]{ManciniMartinazzi} asked whether this result can be extended to balls in dimension $N\geq3$. Equation~\eqref{eq:mainexp} answers this question in the unperturbed variational case and gives the explicit decay rate. Since~$\En(U_\mu)\to0$ as~$\mu\to0^+$ (Proposition~\ref{prop:small}), by \eqref{eq:mainexp}, we know $\Lambda_N^\ddagger=\max_{\mu>0}\En(U_\mu)>\Lambda_N$ can be attained. Thus, for every $\Lambda\in(\Lambda_N,\Lambda_N^\ddagger)$, there are two solutions with Dirichlet energy equal to $\Lambda$. This proves Theorem \ref{th:energy} (iii).

The height parametrization reduces compactness to the two limits~$\mu\to0,\infty$; for the large height, we have the following dichotomy:

\begin{theorem}\label{th:compact}
Let~$N\geq3$. For every positive solution sequence $\{(\lambda_j,u_j)\}$ of \eqref{eq:PDE}, up to a subsequence, one of the following properties holds.
\begin{enumerate}
\item $\{(\lambda_j,u_j)\}$ converges in~$\RR\times C^1(\overline{\B})$ to a positive solution of~\eqref{eq:PDE} or to $(0,0)$.
\item $u_j(0)\to\infty$, $\lambda_j\to0$ and~$\En(u_j)\to\Lambda_N$. Moreover, $u_j\rightharpoonup0$ in~$W_0^{1,N}(\B)$ and~$u_j\to0$ in~$C^1$ on every compact subset of~$\overline{\B}\setminus\{0\}$. As Radon measures on~$\overline{\B}$, we have
\begin{equation*}
|\nabla u_j|^N\md x\rightharpoonup\Lambda_N\delta_0\,,\qquad
\lambda_j u_j^{\frac{N}{N-1}} e^{u_j^{\frac{N}{N-1}}}\md x\rightharpoonup\Lambda_N\delta_0\,.
\end{equation*}
\end{enumerate}
\end{theorem}

For the prescribed multiplier problem, we will prove that $\lambda_\mu\to0$ in the limits~$\mu\to0^+$ and~$\mu\to\infty$. Then $\lambda_N^\ddagger=\max_{\mu>0}\lambda_\mu$ is attained by continuity. Thus, the threshold of Giacomoni, Prashanth and Sreenadh~\cite{GPS} is the attained value~$\lambda_N^\ddagger=\max_{\mu>0}\lambda_\mu$ on the ball.

\begin{corollary}\label{cor:lambda}
Let~$N\geq3$. Then there exists~$\lambda_N^\ddagger\in(0,\infty)$, such that~\eqref{eq:PDE} has at least two positive solutions for $0<\lambda<\lambda_N^\ddagger$, at least one positive solution for~$\lambda=\lambda_N^\ddagger$, and no solution for~$\lambda>\lambda_N^\ddagger$.
\end{corollary}

\subsubsection{\texorpdfstring{Perturbed equations}{Perturbed equations}}
We consider the perturbed case. For the perturbed problems on planar domains, Thizy~\cite[Proposition~2.1]{ThizyPerturbed} studied the extremal problem\[\sup_{\|u\|_{H_0^1}^2\leq4\pi}\int_\Omega(1+g(u))e^{u^2}\md x,\] where~$g(t)\to0$ as~$t\to\infty$, and found a Green-function contribution away from the concentration region. Chen, Jiang, Lu and Zhu~\cite{CJLuZhu} later obtained refined estimates for~$L^p$ perturbations.

We consider following perturbed problem on high-dimensional balls:
\begin{equation}\label{ext:pde}
 -\Delta_Nu=\lambda A(u)u^\theta e^{u^{\frac{N}{N-1}}}\quad\text{in }\B,\qquad
 u>0\quad\text{in }\B,\qquad u=0\quad\text{on }\partial\B .
\end{equation}
We study the two cases $\theta=1/{(N-1)}$ and $\theta=N-1$. The coefficient $A$ is Borel measurable on $(0,\infty)$ and satisfies $0<c\leq A\leq C<\infty$ and $A(t)\to1$ as $t\to\infty$. In the variational case $\theta=1/(N-1)$, we additionally assume that for some $d\in\RR$,
\begin{equation}\tag{$I_d$}\label{ext:inc}
 \lim_{t\to\infty}\sup_{-1\leq s\leq0}
 \left|t^{\frac{N^2}{(N-1)^2}}\big[A(t+t^{-\frac{1}{N-1}}s)-A(t)\big]-ds\right|=0 .
\end{equation} 
\begin{theorem}\label{ext:pert}
Let $N\geq3$, $\theta=\frac{1}{N-1}$.  Let $A$ be Borel measurable on $(0,\infty)$, satisfying $0<c\leq A\leq C<\infty$ and $A(t)\to1$ as $t\to\infty$. Suppose that $A$ satisfies \eqref{ext:inc} and $(\lambda,u)$ is a solution of~\eqref{ext:pde} with $u(0)=\mu$. As $\mu\to\infty$, we have
\begin{equation}\label{ext:exp}
 \frac{\En(u)}{\Lambda_N}
 =1+\left(e^{-H_{N-1}}\int_0^\infty A(\mu^{-\frac{1}{N-1}}t)t^{\frac{N}{N-1}} e^{-t}\md t-\frac{{(N-1)^2}}{N}d\right)\mu^{-\frac{N^2}{(N-1)^2}}
       +o\left(\mu^{\frac{-N^2}{(N-1)^2}}\right) .
\end{equation}
\end{theorem}

Theorem~\ref{ext:pert} treats the perturbed variational equation with
$\theta=1/(N-1)$. 
Following open problem 4, Mancini and
Martinazzi proposed a similar conjecture, but the prefactor $u^{\frac{1}{N-1}}$
in~\eqref{eq:PDE} is replaced by $u^{N-1}$; see \cite[(67)]{ManciniMartinazzi}. Here is the answer to this conjecture. 
For $\theta=N-1$ and $A\equiv1$,
Theorem~\ref{ext:power} proves the conjectured energy limit. It also
identifies the leading term, showing that the Dirichlet energy approaches
$\Lambda_N$ from below. Both expansions hold along any sequence of
positive solutions with $\mu=u(0)\to\infty$.

\begin{theorem}\label{ext:power}
Let $N\geq3$, $\theta=N-1$ and $A\equiv1$. If $(\lambda,u)$ is a solution of~\eqref{ext:pde} with $u(0)=\mu$, then
\begin{equation}\label{ext:67}
 \frac{\En(u)}{\Lambda_N}
 =1-(N-1)(N-2)\mu^{-\frac{N}{N-1}}+O\left(\mu^{-\frac{2N}{N-1}}\right)\qquad\text{as }\mu\to+\infty.
\end{equation}
Moreover, $\lambda\mu^N\to N^N e^{N-2-H_{N-1}}$ and $-\mu^{\frac{1}{N-1}} u'(1)\to N$.
\end{theorem}

The energy expansion also yields an attainment result for a class of perturbed Moser--Trudinger functionals on balls in dimension~$N\geq 3$. For continuous~$A$ satisfying the hypotheses of Theorem~\ref{ext:pert} with $d=0$, the associated functional has a finite and attained supremum at the sharp energy~$\Lambda_N$. If~$A$ is also locally Lipschitz on $(0,\infty)$, the positive constrained critical points have a finite, attained upper energy threshold~$\Lambda^\ddagger(A)>\Lambda_N$, with at least two distinct positive critical points at every energy in $(\Lambda_N,\Lambda^\ddagger(A))$. These conclusions are stated in Corollary~\ref{ext:attain}.

\subsection{\texorpdfstring{Organization of the paper}{Organization of the paper}}

In Section~\ref{sec:shooting}, we  derive the variational equation and establish the regularity and radial symmetry of its positive solutions. We prove that the solutions of the variational equation are uniquely determined by their initial values and depend continuously on them.
Section~\ref{sec:section 3} deals with the large-height case. We identify the bubble and its first variation on fixed rescaled balls. Then we extend the expansion to logarithmic radii and provide the comparison property for the scaling solutions.
In Section~\ref{sec:mass}, we divide the domain into three parts and estimate the corresponding integrals. In Section~\ref{sec:consequences}, we prove the main results for the unperturbed case.
Finally, in Section~\ref{ext:section}, we address the perturbed case.

\section{Preliminaries}\label{sec:shooting}
First, we present a direct consequence of the Moser--Trudinger inequality.
\begin{lemma}\label{lem:variational}
For every $u\in W_0^{1,N}(\B)$, $a>0$ and $1\leq s<\infty$, there are $\rho>0$ and $C<\infty$, depending only on $N,u,a,s$, such that
\begin{equation}\label{eq:localexp}
\sup_{\substack{v\in W_0^{1,N}(\B)\\\|v-u\|_{W_0^{1,N}(\B)}\leq\rho}}\left\|e^{a|v|^\frac{N}{N-1}}\right\|_{L^s(\B)}\leq C\,.
\end{equation}
\end{lemma}
\begin{proof}
Let $u_M=\max\{-M,\min\{u,M\}\}$ for $M>0$. Then $u_M\in W_0^{1,N}(\B)$ and
\begin{equation*}
\|u-u_M\|_{W_0^{1,N}(\B)}^N=\int_{\{|u|>M\}}|\nabla u|^N\md x\longrightarrow0
\qquad(M\to\infty)\,.
\end{equation*}
Choose $M>0$ and $\rho>0$ so that $2^{\frac{1}{N-1}}sa (\|u-u_M\|_{W_0^{1,N}(\B)}+\rho)^{\frac{N}{N-1}}\leq \alpha_N$. Then
\[2^{\frac{1}{N-1}}sa \|v-u_M\|_{W_0^{1,N}(\B)}^\frac{N}{N-1}\leq\alpha_N\qquad\text{ for }\|v-u\|_{W_0^{1,N}(\B)}\leq\rho.\]
Using $|v|^\frac{N}{N-1}\leq 2^{\frac{1}{N-1}}(M^{\frac{N}{N-1}}+|v-u_M|^{\frac{N}{N-1}})$ and applying~\eqref{eq:moser}, we obtain
\begin{equation*}
\left\|e^{a|v|^{\frac{N}{N-1}}}\right\|_{L^s(\B)}^s
\leq e^{sa 2^{\frac{1}{N-1}} M^\frac{N}{N-1}}\int_{\B}e^{sa 2^{\frac{1}{N-1}}\left|v-u_M\right|^{\frac{N}{N-1}}}\md x
\leq e^{sa 2^{\frac{1}{N-1}} M^{\frac{N}{N-1}}}C_{\mathrm{MT}}(\alpha_N).
\end{equation*}
 This proves~\eqref{eq:localexp}.
\end{proof}
\subsection{The variational equation}
For $1\leq s<\infty$, the Sobolev and Rellich theorems imply that $W^{1,N}_0(\B)$ embeds continuously and compactly into $ L^s(\B)$~\cite[Chapters~4 and~6]{AF}. And $W^{1,N}_0(\B)$ is reflexive and uniformly convex~\cite[Chapters~3 and~4]{Brezis}.
The functionals $\F,\En:W_0^{1,N}(\B)\to\RR$ given by \eqref{eq:def of E and D} are of class~$C^1$ (see Struwe~\cite{Struwe}). For all $u,\varphi\in W_0^{1,N}(\B)$,
\begin{equation}\label{eq:derivatives}
\begin{aligned}
\F'(u)[\varphi]&=\frac{N}{N-1}\int_{\B}\sgn(u)|u|^{\frac{1}{N-1}} e^{|u|^{\frac{N}{N-1}}}\varphi\md x\,,\\
\En'(u)[\varphi]&=N\int_{\B}|\nabla u|^{N-2}\nabla u\cdot\nabla\varphi\md x\,.
\end{aligned}
\end{equation}

Fix $\Lambda>0$. Since $\En'(u)[u]=N\Lambda>0$ for every $u\in\mathcal M_\Lambda$, the implicit function theorem gives $\mathcal M_\Lambda$ the structure of a $C^1$ hypersurface in~$W_0^{1,N}(\B)$.
Suppose $u\in\mathcal M_\Lambda$ is positive almost everywhere and is a critical point of~$\F|_{\mathcal M_\Lambda}$. For every $\varphi\in W_0^{1,N}(\B)$, we have
\begin{equation*}
\F'(u)=\frac{\F'(u)[u]}{N\Lambda}\,\En'(u).
\end{equation*}
Thus $u$ is a weak solution of~\eqref{eq:PDE} with $\lambda^{-1}=\Lambda^{-1}\int_{\B}u^{\frac{N}{N-1}} e^{u^{\frac{N}{N-1}}}\md x>0$.

Conversely, let $(\lambda,u)\in\RR\times W_0^{1,N}(\B)$ be a positive weak solution of~\eqref{eq:PDE}. Testing with~$u$ gives
\begin{equation}\label{eq:energyid}
\En(u)=\lambda\int_{\B}u^{\frac{N}{N-1}} e^{u^{\frac{N}{N-1}}}\md x\,.
\end{equation}
 Since $\En(u)>0$, \eqref{eq:energyid} gives $\lambda>0$. Then we have $\F'(u)=\frac{1}{\lambda(N-1)}\,\En'(u)$, so $u$ is a critical point of~$\F|_{\mathcal M_{\En(u)}}$.

\subsection{Boundedness and radial symmetry}

We study the properties of solutions to the equation corresponding to the critical points, including their regularity and symmetry. We refer to ~\cite[Proposition~1.3]{Guedda} and~\cite[Theorem~1]{Lieberman} for the following regularity result.

\begin{lemma}\label{lem:signedbound}
Let $N\geq3$, $1<s<\infty$ and $h\in L^s(\B)$. If $v\in W^{1,N}_0(\B)$ is a weak solution of $-\Delta_Nv=h$ in~$\B$, then
\begin{equation*}
\|v\|_{L^\infty(\B)}\leq C(N,s,\|h\|_{L^s(\B)})\,.
\end{equation*}
Moreover, for every $M>0$ there are $\gamma\in(0,1)$ and $C>0$, depending only on $N$ and~$M$, such that if $h\in L^\infty(\B)$ and $\|h\|_{L^\infty(\B)}+\|v\|_{L^\infty(\B)}\leq M$, then $v\in C^{1,\gamma}(\overline{\B})$ and satisfies
\begin{equation*}
\|v\|_{C^{1,\gamma}(\overline{\B})}\leq C\,.
\end{equation*}
\end{lemma}

Next, we present the radial symmetry property of the critical points.

\begin{lemma}\label{lem:reg}
Let $N\geq3$ and let $(\lambda,u)\in\RR\times W_0^{1,N}(\B)$ be a positive weak solution of~\eqref{eq:PDE}. Then $u \in C^{1,\gamma}\left(\overline{\B}\right)$ for some $\gamma\in(0,1)$ and $u$ is radial about the origin. For every $0<r\leq1$, $u=u(r)$ satisfies $u'(r)<0$ and
\begin{equation}\label{eq:radialflux}
r^{N-1}(-u'(r))^{N-1}=\lambda\int_0^r s^{N-1} u(s)^{\frac{1}{N-1}} e^{u(s)^{\frac{N}{N-1}}}\md s\,.
\end{equation}
\end{lemma}

\begin{proof}
Write $h=\lambda u^{\frac{1}{N-1}} e^{u^{\frac{N}{N-1}}}$ in Lemma~\ref{lem:signedbound}, where $\lambda>0$ by~\eqref{eq:energyid}. Take $a=3$ and $s=1$ in \eqref{eq:localexp}, we have $h\in L^2(\B)$. Lemma~\ref{lem:signedbound} yields $u\in L^\infty(\B)\cap C^{1,\gamma}(\overline{\B})$.
By Serra's symmetry theorem~\cite[Theorem~1(a)]{Serra}, $u$ is radially symmetric.

Testing~\eqref{eq:PDE} with $x\mapsto\psi(|x|)$ for $\psi\in C_c^\infty((0,1))$, we obtain 
\begin{equation*}
\frac{\md}{\md r}\bigl(-r^{N-1}|u'(r)|^{N-2}u'(r)\bigr)=r^{N-1} h(r)
\qquad\text{in }\mathcal D'(0,1)\,.
\end{equation*}
It follows that
\begin{equation*}
  -  r^{N-1}|u'(r)|^{N-2}u'(r)=\int_0^r s^{N-1} h(s)\md s\qquad\text{ for }0<r\leq 1.
\end{equation*}
Thus $u'(r)<0$ and~\eqref{eq:radialflux} follows. Moreover, for $0<r\leq1$,~\eqref{eq:radialflux} gives
\begin{equation*}
0<-u'(r)\leq\left(\frac{\|h\|_{L^\infty(\B)}}{N}\right)^{\frac{1}{N-1}} r^{\frac{1}{N-1}}\,.
\end{equation*}
Thus $u'(0)=0$. Since $u(1)=0$, strict decrease gives $u(r)>0$ for all $0\leq r<1$.
\end{proof}

\subsection{The height parameter}
we will parameterize the solutions of~\eqref{eq:PDE} by their height; that is, we prove that these solutions are uniquely determined by their values at the origin. First, we present the relevant results for the ODE.

\begin{lemma}\label{lem:ode}
Let $I=[t_-,t_+]$ be a compact interval, $D\sub\RR^d$ open, and $\Theta$ a metric space. Suppose that $F:I\times D\times\Theta\to\RR^d$ is continuous
in $(t,y,\theta)$ and locally Lipschitz in $y$ in
the following sense. For every pair of compact sets $K_D\subset D$
and $K_\Theta\subset\Theta$, there exists a constant
$L=L(K_D,K_\Theta)>0$ such that
\[
    |F(t,y,\theta)-F(t,z,\theta)|\le L|y-z|
    \qquad
    \text{for all } t\in I,\ \theta\in K_\Theta,\ y,z\in K_D.
\] Let $\theta_0\in\Theta$ and let $y_0$ solve $y_0'(t)=F(t,y_0(t),\theta_0)$ on~$I$ with $y_0(I)\Sub D$. For $t_*\in\{t_-,t_+\}$, if $\theta_j\to\theta_0$ in~$\Theta$ and $\xi_j\to y_0(t_*)$ in~$D$. then, the solution of $y_j'(t)=F(t,y_j(t),\theta_j)$ with $y_j(t_*)=\xi_j$ exists on~$I$ for all large~$j$ and converges to~$y_0$ in~$C^1(I;\RR^d)$.
\end{lemma}

\begin{proof}
First, we choose $t_*=t_-$ and  $\delta>0$ so that the tube $K=\{(t,y):t\in I,\ |y-y_0(t)|\leq\delta\}$ lies in~$I\times D$. 
By uniform continuity, we have
\begin{equation*}
\delta_j=\sup_{(t,y)\in K}|F(t,y,\theta_j)-F(t,y,\theta_0)|\to0\,.
\end{equation*}
There exists a local solution for large~$j$ by Picard's theorem. And Gronwall's inequality gives, while the solution stays in~$K$,
\begin{equation*}
|y_j(t)-y_0(t)|\leq e^{L|I|}\bigl(|\xi_j-y_0(t_-)|+|I|\delta_j\bigr)\,.
\end{equation*}
For large~$j$ this bound is less than $\delta/2$. Thus there is no exit from the tube, and a terminal time before~$t_+$ would give a limit state inside the tube by boundedness of~$y_j'$. Then we can extend the solution locally. It follows that $y_j$ exists on~$I$, and the differential equations give $\|y_j'-y_0'\|_{C(I;\RR^d)}\leq L\|y_j-y_0\|_{C(I;\RR^d)}+\delta_j$, proving the convergence in~$C^1$. By reversing the time, we deduce the estimate for the case~$t_*=t_+$.
\end{proof}

\begin{proposition}\label{prop:shoot}
Let $N\geq3$ and $f(t)=t^{\frac{1}{N-1}}e^{t^{\frac{N}{N-1}}}$ for $t\geq0$. 
\begin{enumerate}
    \item For each $\mu>0$, there is a unique radial profile $V_\mu\in C^1([0,\tau(\mu)])$ with finite first zero~$\tau(\mu)>0$, which is positive on~$[0,\tau(\mu))$, solves $-\Delta_NV_\mu=f(V_\mu)$ weakly in~$B_{\tau(\mu)}$, and satisfies
\begin{equation*}
V_\mu(0)=\mu\,,\qquad V_\mu'(0)=0\,,\qquad V_\mu(\tau(\mu))=0\,,\qquad V_\mu'(\tau(\mu))<0\,.
\end{equation*}
\item The positive weak solutions of~\eqref{eq:PDE} are precisely the pairs $(\lambda_\mu,U_\mu)$ with $\mu>0$, given by
\begin{equation}\label{eq:shoot}
\lambda_\mu=\tau(\mu)^N\,,\qquad U_\mu(r)=V_\mu(\tau(\mu)r)\qquad(0\leq r\leq1)\,.
\end{equation}
\item The maps $\mu\mapsto\tau(\mu)$ and $\mu\mapsto U_\mu$ are continuous from~$(0,\infty)$ into $(0,\infty)$ and $C^1(\overline{\B})$, respectively.
\end{enumerate}
\end{proposition}

\begin{proof}
First, we prove a local uniqueness result by means of the contraction mapping principle. Define $G(V,t)=t^{-(N-1)}\int_0^t s^{N-1} f(V(s))\md s$ for $t>0$, with $G(V,0)=0$ by continuity. We consider the following integral equation:
\begin{equation}\label{eq:volterra}
V(r)=\mu-\int_0^r G(V,t)^{\frac{1}{N-1}}\md t\,,\qquad
\end{equation}
Fix $0<\mu_-\leq\mu_+$. When $\mu_-/2\leq V_i\leq 2\mu_+$ for $i=1,2$, one has $ \frac {ct} N\leq G(V_i,t)\leq  \frac {Ct} N$. By the Lipschitz property of $f$, we have
\begin{equation}\label{eq:centerlip}
|G(V_1,t)^{\frac{1}{N-1}}-G(V_2,t)^{\frac{1}{N-1}}|
\leq \tilde C t^{\frac{1}{N-1}}\bigl(\|V_1-V_2\|_{C([0,t])}\bigr)\,,
\end{equation}
Choose $R>0$ with
\begin{equation*}
\left(\max_{[{\mu_-}/2,\,2\mu_+]}f\right)^{\frac{1}{N-1}}\frac{(1/N)^{\frac{1}{N-1}} R^{\frac{N}{N-1}}}{N/(N-1)}\leq\frac{\mu_-}{2}\,,\qquad
\frac{\tilde C R^{\frac{N}{N-1}}}{N/(N-1)}\leq\frac12\,.
\end{equation*}
For $\mu\in[\mu_-,\mu_+]$, the right-hand side of~\eqref{eq:volterra} maps the closed ball $\|V-\mu\|_{C([0,R])}\leq\mu_-/2$ into itself and is a contraction by~\eqref{eq:centerlip}. Consequently, it admits a unique fixed point $V_\mu$, which is $C^1$, with $V_\mu'(t)=-G(V_\mu,t)^{\frac{1}{N-1}}$ and $V_\mu'(0)=0$. Any $C^1$ radial solution of $-\Delta_NV=f(V)$ with~$V(0)=\mu$ satisfies~\eqref{eq:volterra} and lies in the contraction ball after restriction to a short enough interval, so local uniqueness follows.
Furthermore, we can obtain the estimate near the origin. By~\eqref{eq:volterra}, for $\mu,\nu\in[\mu_-,\mu_+]$, we have $\|V_\mu-V_\nu\|_{C([0,R])}\leq2|\mu-\nu|$, and~\eqref{eq:centerlip} gives $\|V_\mu'-V_\nu'\|_{C([0,R])}\leq CR^{\frac{1}{N-1}}|\mu-\nu|$. Also, $G(V_\mu,r)/r\to f(\mu)/N$ as $r\to0^+$, so
\begin{equation*}
V_\mu'(r)=-\left({f(\mu)}/{N}\right)^{\frac{1}{N-1}} r^{\frac{1}{N-1}}+o(r^{\frac{1}{N-1}})\qquad(\text{as }r\to0^+)\,.
\end{equation*}

Let $P_{V_\mu}=r^{N-1}(-V'_\mu)^{N-1}$. As long as $V_\mu>0$, $(V_\mu,P_{V_\mu})$ satisfies the system:
\begin{equation}\label{eq:system}
V'_\mu=-{P_{V_\mu}^{\frac{1}{N-1}}}/{r}\,,\qquad P_{V_\mu}'=r^{N-1} f(V_\mu)\,.
\end{equation}
With the data at~$R$, this system is locally Lipschitz in $(V_\mu,P_{V_\mu})$ on the positive quadrant. On the maximal positive interval, $0<V_\mu(r)\leq\mu$ and, for $r\geq R$,
\begin{equation*}
P_{V_\mu}(R)\leq P_{V_\mu}(r)\leq P_{V_\mu}(R)+\left(\max_{[0,\mu]} f\right)\int_R^r s^{N-1}\md s\,.
\end{equation*}
Integrating $V'_\mu(r)\leq-P_{V_\mu}(R)^{\frac{1}{N-1}}/r$ gives $V_\mu(r)\leq V_\mu(R)-P_{V_\mu}(R)^{\frac{1}{N-1}}\log(r/R)$, so the positive interval has a finite endpoint~$\tau(\mu)$. Both $V_\mu$ and $P_{V_\mu}$ have limits at $\tau(\mu)$ by monotonicity. A positive limit of~$V_\mu(\tau(\mu))$ would allow continuation. Thus $V_\mu(\tau(\mu))=0$, and $P_{V_\mu}(\tau(\mu))>0$ gives the derivative $V'_\mu(\tau(\mu))=-P_{V_\mu}(\tau(\mu))^{\frac{1}{N-1}}/(\tau(\mu))<0$ by~\eqref{eq:system}. This yields the $C^1$ profile $V_\mu$ up to the first zero and uniqueness by continuation from the center.
By integration by parts, $V_\mu$ solves the weak equation $-\Delta_NV_\mu=f(V_\mu)$. 

Conversely, for a positive weak solution $(\lambda,u)$ of~\eqref{eq:PDE}, \eqref{eq:energyid} gives $\lambda>0$ and Lemma~\ref{lem:reg} deduces that $u\in C^1$ is radially symmetric. By uniqueness, we have $r\mapsto u(r/\lambda^{1/N})$ is $V_{u(0)}$, and the first zero of $V_{u(0)}$ is~$\lambda^{1/N}$.

Next, fix $\mu_0>0$ and consider $\mu\to\mu_0$. Choose radii $0<r_-<r_*<r_+<\tau(\mu_0)$. By reducing $R$ if necessary, we may assume $R<r_+$. Applying Lemma~\ref{lem:ode} to~\eqref{eq:system} on $[R, r_+]$, together with $\|V_\mu-V_{\mu_0}\|_{C([0,R])}\leq2|\mu-\mu_0|$, we have~$V_\mu\to V_{\mu_0}$ in $C^1([0,r_+])$ and~$P_{V_\mu}\to P_{V_{\mu_0}}$ in $C([0,r_+])$. Set $s_*=V_{\mu_0}(r_*)>0$. For $0\leq s\leq s_*$ write $\bar{r}_\mu(s)$ for the radius such that $V_\mu(\bar{r}_\mu(s))=s$. For $\mu\to\mu_0$, strict decrease and convergence at~$r_\pm$ give a unique radius $\bar{r}_\mu(s_*)\in(r_-,r_+)$. On $[r_-,r_+]$, the derivative $-V_{\mu_0}'$ has a positive minimum and ${P_{{V}_{\mu_0}}}'$ is bounded. The mean value theorem then gives
\begin{equation*}
|(\bar{r}_\mu(s_*), P_{V_\mu}(\bar{r}_\mu(s_*)))-(r_*,P_{V_{\mu_0}}(r_*))|
\leq C\|(V_\mu,P_{V_\mu})-(V_{\mu_0},P_{V_{\mu_0}})\|_{C([r_-,r_+];\RR^2)}.
\end{equation*}
Differentiating with respect to $s=V_\mu$ in~\eqref{eq:system} gives the inverse system:
\begin{equation}\label{eq:inverse}
\frac{\md \bar{r}_\mu}{\md s}=-\bar{r}_\mu(s) \cdot\left(P_{V_\mu}(\bar{r}_\mu(s))\right)^{-\frac{1}{N-1}},\quad
\frac{\md P_{V_\mu}(\bar{r}_\mu(s))}{\md s}=-\bar{r}_\mu^N f(s)\left(P_{V_\mu}(\bar{r}_\mu(s))\right)^{-\frac{1}{N-1}}.
\end{equation}
Lemma~\ref{lem:ode} with the convergent data at~$s_*$ gives uniform convergence of $(\bar{r}_\mu, P_{V_\mu}(\bar{r}_\mu))$ on~$[0,s_*]$. Taking $s=0$ gives $\tau(\mu)=\bar{r}_\mu(0)\to\tau(\mu_0)$ and $P_{V_\mu}(\tau(\mu))\to P_{V_{\mu_0}}(\tau(\mu_0))$ as $\mu\to\mu_0$.

Finally, we prove the $C^1$ convergence of $U_\mu$. Fix $\rho_1\in(r_*/\tau(\mu_0),r_+/\tau(\mu_0))$. On~$[0,\rho_1]$ we use~\eqref{eq:shoot} and the convergence of $V_\mu$ in~$C^1([0,r_+])$, since $\tau(\mu)\rho_1<r_+$ for~$\mu\to \mu_0$. On $[\rho_1,\,1]$, notice that $-\bar{r}_\mu'(s)/\tau(\mu)$ has a positive lower bound $c$ on~$[0,s_*]$ by~\eqref{eq:inverse} when ~$\mu\to\mu_0$. For $\rho_1\leq \rho\leq1$, we have
\begin{equation*}
\begin{aligned}
c|U_\mu(\rho)-U_{\mu_0}(\rho)|
&\le
|\bar{r}_\mu(U_\mu(\rho))/(\tau(\mu))-\bar{r}_\mu(U_{\mu_0}(\rho))/(\tau(\mu))|\\
&=|\bar{r}_{\mu_0}(U_{\mu_0}(\rho))/(\tau(\mu_0))-\bar{r}_\mu(U_{\mu_0}(\rho))/(\tau(\mu))|\\
&\le \|\bar{r}_{\mu_0}(\cdot)/\tau(\mu_0)-\bar{r}_{\mu}(\cdot)/\tau(\mu)\|_{C([0,s_*])}.
\end{aligned}
\end{equation*}
In addition, by~\eqref{eq:shoot} and~\eqref{eq:system}, the derivative is $U_\mu'(\rho)=- P_{V_\mu}(\bar{r}_\mu(U_\mu(\rho)))^{\frac{1}{N-1}}/\rho$. Uniform convergence of $P_{V_\mu}(\bar{r}_\mu)$ on $[0,s_*]$ gives $U_\mu\to U_{\mu_0}$ in $C^1[\rho_1,1]$. This proves the $C^1$ convergence on~$\overline{\B}$.
\end{proof}

At the end of this section, we present the estimate as $\mu\to0^+$. For this limiting case, let $W_0\in C^1([0,S_0])$ be the radial solution of $-\Delta_N W_0=W_0^{\frac{1}{N-1}}$ in~$B_{S_0}(0)$ with $W_0(0)=1$ and $W_0'(0)=0$, where $S_0\in(0,\infty)$ is its first zero.
\begin{proposition}\label{prop:small}
Let $N\geq3$. $W_0$ and $S_0$ are as defined in the preceding paragraph. When $\mu\to0^+$, we have
\begin{align*}
\lambda_\mu&=S_0^N\mu^{N-\frac{N}{N-1}}(1+o(1))\,,\qquad
\En(U_\mu)=\En(W_0(S_0|\cdot|))\mu^N(1+o(1))\,,\\
\frac{U_\mu}{\mu}&\to W_0(S_0|\cdot|)\qquad\text{in }C^1\left(\overline{\B}\right).
\end{align*}
\end{proposition}

\begin{proof}
To prove this proposition, we adopt the same strategy as in the proof of Proposition~\ref{prop:shoot}.
For $V_\mu$ given by Proposition~\ref{prop:shoot}, we define $W_\mu(r)=\mu^{-1}V_\mu\left(\mu^{\frac{N-2}{N-1}} r\right)$ with the first zero $S_\mu=\tau(\mu)\mu^{\frac{2-N}{N-1}}$. Let ${\tilde f}_\mu(t)=t^{\frac{1}{N-1}} e^{(\mu t)^{\frac{N}{N-1}}}$ for $t\geq0$, then $W_\mu$ satisfies
\begin{equation*}
-\Delta_N W_\mu={\tilde f}_\mu(W_\mu)\quad\text{in }B_{S_\mu}(0)\,,\qquad
W_\mu(0)=1\,,\qquad W_\mu'(0)=0\,.
\end{equation*}
Then $W_\mu$ satisfies the following integral equation:
\[
W_\mu(r)=1-\int_0^r G_{\mu}(W_\mu,t)^{\frac{1}{N-1}}\,dt,
\quad\text{ with }
G_{\mu}(W,t)=t^{-(N-1)}\int_0^t s^{N-1} {\tilde f}_\mu(W(s))\,ds.
\]
Similar to Proposition~\ref{prop:shoot}, by applying the contraction mapping principle, we can prove that there exists $R>0$ such that $|W_\mu(r)-1|\leq 1/2$ for $0\leq r\leq R$. Moreover, we have the following estimates:
\[
|G_{\mu}(W_\mu,t)^{\frac{1}{N-1}}-G_{0}(W_0,t)^{\frac{1}{N-1}}|
\le Ct^{\frac{1}{N-1}}\left(\|W_\mu-W_0\|_{C([0,t])}+\|{\tilde f}_\mu-{\tilde f}_0\|_{C([1/2,\,2])}\right),
\]
Requiring $\frac{C R^{\frac{N}{N-1}}}{N/(N-1)}<1/2$ if necessary, we get:
\[
\|W_\mu-W_0\|_{C([0,R])}
\le \frac12\|W_\mu-W_0\|_{C([0,R])}
+\frac12\|{\tilde f}_\mu-{\tilde f}_0\|_{C([1/2,\,2])}.
\]
Define $P_{W_\mu}(r)=r^{N-1}(-W_\mu'(r))^{N-1}$, together with $W'_\mu(r)=-G_{\mu}(W_\mu,r)^{\frac{1}{N-1}}$, we have
 \begin{equation}\label{eq:convergence of Wmu}
 \|W_\mu-W_0\|_{C^1([0,R])}+\|P_{W_\mu}-P_{W_0}\|_{C([0,R])}\leq C\mu^{\frac{N}{N-1}}.
 \end{equation}
Choose radii $0<R_-<R<R_+<S_0$. On $[R,R_+]$, $(W_\mu,\, P_{W_\mu})$ satisfies
\begin{equation*}
    \left\{
\begin{aligned}
    W'_\mu(r)&=-(P_{W_\mu}(r))^{\frac{1}{N-1}}/r,\\
    P_{W_\mu}'(r)&=r^{N-1}{\tilde f}_\mu(W_\mu(r)).
\end{aligned}
\right.
\end{equation*}
Applying Lemma~\ref{lem:ode} on $[R, R_+]$, we have~$W_\mu\to W_{0}$ in $C^1([0,R_+])$ and~$P_{W_\mu}\to P_{W_0}$ in $C([0,R_+])$.
The Gronwall estimate in Lemma~\ref{lem:ode} shows that the estimate in~\eqref{eq:convergence of Wmu} holds on $[0,R_+]$. Set $s_*=W_{0}(R)>0$. For $0\leq s\leq s_*$ write $\bar{r}_\mu(s)$ for the radius such that $W_\mu(\bar{r}_\mu(s))=s$. The mean value theorem then gives
\begin{equation*}
|(\bar{r}_\mu(s_*), P_{W_\mu}(\bar{r}_\mu(s_*)))-(R,P_{W_0}(R))|
\leq C\|(W_\mu,P_{W_\mu})-(W_{0},P_{W_0})\|_{C([R_-,R_+];\RR^2)}.
\end{equation*}
Notice that $(\bar{r}_\mu,P_{W_\mu}(\bar{r}_{\mu}))$ satisfies the inverse system:
\begin{equation*}
\frac{\md \bar{r}_\mu}{\md s}=-\bar{r}_\mu \cdot\left(P_{W_\mu}(\bar{r}_\mu(s))\right)^{-\frac{1}{N-1}}\,,\quad
\frac{\md P_{W_\mu}(\bar{r}_\mu(s))}{\md s}=-\bar{r}_\mu^N {\tilde f}_\mu(s)\left(P_{W_\mu}(\bar{r}_\mu(s))\right)^{-\frac{1}{N-1}}\,.
\end{equation*}
By Lemma~\ref{lem:ode}, we have $(\bar{r}_\mu, P_{W_\mu}(\bar{r}_\mu))\to(\bar{r}_0, P_{W_0}(\bar{r}_0))$ on~$[0,s_*]$. Hence $S_\mu\to S_0$.

Next, we prove the $C^1$ convergence of $U_\mu/\mu=W_\mu(S_\mu|\cdot|)$. Fix $\rho_1\in(R/S_0,R_+/S_0)$. On~$[0,\rho_1]$ we use the convergence of $W_\mu$ in~$C^1([0,R_+])$. On $[\rho_1,\,1]$, similar to Proposition~\ref{prop:shoot}, we have
\begin{equation*}
\begin{aligned}
c|W_\mu(S_\mu \rho)-W_0(S_0 \rho)|\le \|\bar{r}_{0}(\cdot)/S_0-\bar{r}_{\mu}(\cdot)/S_\mu\|_{C([0,s_*])}\to0\qquad\text{as }\mu\to0^+.
\end{aligned}
\end{equation*}
Since $\frac{\md}{\md \rho}W_\mu(S_\mu\rho)=- P_{W_\mu}(\bar{r}_\mu(W_\mu(S_\mu\rho)))^{\frac{1}{N-1}}/\rho$. Uniform convergence of $P_{W_\mu}(\bar{r}_\mu)$ on $[0,s_*]$ gives $W_\mu(S_\mu|\cdot|)\to W_{0}(S_0|\cdot|)$ in $C^1[\rho_1,1]$. This proves the $C^1$ convergence on~$\overline{\B}$. Finally, recall that $\tau(\mu)$ is the first zero of $V_\mu$, we have
\begin{align*}
\lambda_\mu&=(\tau(\mu))^N=\left(S_\mu \mu^{\frac{N-2}{N-1}}\right)^{N}=S_\mu^N\mu^{N-\frac{N}{N-1}}=S_0^N\mu^{N-\frac{N}{N-1}}(1+o(1))\\
\mathcal{D}(U_\mu)&=\mu^N \mathcal{D}(U_\mu/\mu)=\mu^N\mathcal{D}(W_\mu(S_\mu|\cdot|))=\mu^N\mathcal{D}(W_0(S_0|\cdot|))(1+o(1)).
\end{align*}
\end{proof}

\section{Asymptotic estimates for large heights}\label{sec:section 3}
\subsection{Asymptotics of the multiplier}\label{sec:endpoint}


Following the setup in  Adimurthi, Karthik and Giacomoni~\cite[Section~2]{AKG}, we use the logarithmic coordinate $(t,\,y)$:
\begin{equation}\label{eq:AKGcoordinates}
r=N e^{-t/N}\,,\qquad T(\mu)=N\log\frac{N}{\tau(\mu)}\,,\qquad
y(t,\mu)=V_\mu(r)\quad(t\geq T(\mu))\,.
\end{equation}
For $t>T(\mu)$, we have $y_t=-rV_\mu'(r)/N>0$ and $P_{V_\mu}(r)\coloneqq r^{N-1}(-V'_\mu)^{N-1}=N^{N-1} y_t^{N-1}$. By~\eqref{eq:system}, the transformed equation is $-(y_t^{N-1})_t=rP_{V_\mu}'(r)/N^N=e^{-t}f(y)$, with the initial data $y(T(\mu),\mu)=0$ and $(y(t,\mu),y_t(t,\mu))\to(\mu,0)$ as $t\to\infty$.

\begin{lemma}\label{lem:AKG}
Let $N\geq3$ and let $(\lambda_\mu,U_\mu)$, $\mu>0$, be the positive weak solution pairs of~\eqref{eq:PDE} given by~\eqref{eq:shoot}. Set $\varepsilon=\mu^{-\frac{N}{N-1}}$, $D_\mu=\mu^{\frac{1}{N-1}}[-U_\mu'(1)]$. As $\mu\to+\infty$, we have
\begin{equation}\label{eq:AKG}
D_\mu\to N\,,\qquad
\frac{\lambda_\mu}{\varepsilon}\to N^N e^{-H_{N-1}}\,.
\end{equation}
\end{lemma}

\begin{proof}
The transformed problem is (2.3) in~\cite{AKG} with $n=N$ and $\gamma=\mu$. Write $g=\log f$ on~$(0,\infty)$ with $g(s)=s^{\frac{N}{N-1}}+\frac{1}{N-1}\log s$. A direct computation shows that conditions (H1) and (H2) in~\cite{AKG} hold. Write $g'=g'(\mu)$ and $g''=g''(\mu)$. Then, the equations~(2.10)--(2.11) in~\cite[Theorem~2.2]{AKG} give, as $\mu\to\infty$,
\begin{align*}
y_t(T(\mu),\mu)
&=\frac{N}{(N-1)g'}+\frac{N^2 H_N g''}{(N-1)(g')^3}
 +O\!\left(\frac{(\log g')^2 g''}{(g')^4}+\frac{e^{-(g-\frac{N-1}{N}\mu g')}}{g'}\right)\,,\\
T(\mu)
&=g-\frac{N-1}{N}\mu g'+(N-1)\log\!\left(\frac{(N-1)g'}{N}\right)
 +(N-1)H_N\frac{\mu g''}{g'}+\mathcal R(\mu)\,,\\
\mathcal R(\mu)
&=O\!\left(\frac{(\log g')^2}{g'}
 +\frac{(\log g')^{\frac{N}{N-1}}}{(g')^{\frac{1}{N-1}}}+e^{-(g-\frac{N-1}{N}\mu g')}\right)\,.
\end{align*}
We obtain $y_t(T(\mu),\mu)=\mu^{-{\frac{1}{N-1}}}(1+o(1))$, $\mathcal R(\mu)=o(1)$ and $T(\mu)=\frac{N}{N-1}\log\mu+H_{N-1}+o(1)$ as $\mu\to\infty$.
By~\eqref{eq:shoot} and~\eqref{eq:AKGcoordinates}, we have
\begin{equation*}
D_\mu=N\mu^{\frac{1}{N-1}} y_t(T(\mu),\mu)=N(1+o(1)),\qquad
\frac{\lambda_\mu}{\varepsilon}=N^N \mu^{\frac{N}{N-1}}e^{-T(\mu)}=N^Ne^{-H_{N-1}+o(1)}.
\end{equation*}
Hence~\eqref{eq:AKG} holds.
\end{proof}

\subsection{Rescaling and the first variation}\label{sec:bubble}
We rescale $U_\mu$ about its maximum at the origin. The multiplier
asymptotics from the preceding subsection ensure that the rescaled
radius tends to infinity. We identify the limiting radial profile,
derive the first-order expansion of the rescaled solution on fixed
balls.

For the solution pairs $(\lambda_\mu,U_\mu)$ in~\eqref{eq:shoot}, with $\varepsilon=\mu^{-\frac{N}{N-1}}$, define $r_\mu>0$ and the rescaled profile by
\begin{equation}\label{eq:scale}
\begin{aligned}
r_\mu^N\lambda_\mu\mu^{\frac{N}{N-1}}e^{\mu^{\frac{N}{N-1}}}=N^N,\quad R_\varepsilon=r_\mu^{-1},\quad
\eta_\varepsilon(r)=\mu^{\frac{1}{N-1}}\bigl(U_\mu(r_\mu r)-\mu\bigr)
\quad (0\leq r\leq R_\varepsilon).
\end{aligned}
\end{equation}
Then~$-\Delta_N\eta_\varepsilon(r)=\mu r_\mu^N(-\Delta_N U_\mu)(r_\mu r)$ in the weak sense. By~\eqref{eq:PDE} and~\eqref{eq:scale}, we have
\begin{equation}\label{eq:etaequation}
\begin{aligned}
-\Delta_N\eta_\varepsilon&=N^N f_\varepsilon(\eta_\varepsilon)
\quad\text{in }B_{R_\varepsilon}\,,\qquad \eta_\varepsilon(0)=\eta_\varepsilon'(0)=0\,,\\
f_\varepsilon(y)&=(1+\varepsilon y)^{\frac{1}{N-1}}
 \exp\!\left(\frac{(1+\varepsilon y)^{\frac{N}{N-1}}-1}{\varepsilon}\right)
\quad (\text{ for }1+\varepsilon y>0)\,.
\end{aligned}
\end{equation}
Notice that $1+\varepsilon\eta_\varepsilon(r)=U_\mu(r_\mu r)/\mu$ is positive for $r<R_\varepsilon$ and vanishes at $R_\varepsilon$. For $y$ in any bounded interval, the identity
\begin{equation*}
\frac{(1+\varepsilon y)^{\frac{N}{N-1}}-1}{\varepsilon}
=\frac{N}{N-1}y\int_0^1(1+\varepsilon yz)^{\frac{1}{N-1}}\md z
\end{equation*}
gives the smooth extension of~$f_\varepsilon(y)$ in~$(\varepsilon,y)$ across~$\varepsilon=0$, with
\begin{equation}\label{eq:def of f0 and B}
\begin{aligned}
f_0(y)&=e^{\frac{N}{N-1}y}\,,\qquad
\left.\frac{\partial}{\partial_\varepsilon} \right|_{\varepsilon=0}f_\varepsilon(y)=e^{\frac{N}{N-1}y}B(y),\\ B(y)&=\frac{1}{N-1}y+\frac{N}{2(N-1)^2}y^2.
\end{aligned}
\end{equation}
By~\eqref{eq:etaequation}, ~$P_\varepsilon(r)\coloneqq r^{N-1}(-\eta_\varepsilon'(r))^{N-1}$ satisfies
\[P_\varepsilon(0)=0 \quad\text{ and } \quad P_\varepsilon'=N^N r^{N-1} f_\varepsilon(\eta_\varepsilon) \quad \text{for }0<r<R_\varepsilon.\]
At~$\varepsilon=0$, for $r\geq0$, we define
\begin{equation}\label{eq:bubble}
\eta_0(r)\coloneqq-(N-1)\log(1+r^{\frac{N}{N-1}}),\quad
P_0(r)\coloneqq r^{N-1}(-\eta_0'(r))^{N-1}=\left(\frac{Nr^{\frac{N}{N-1}}}{1+r^{\frac{N}{N-1}}}\right)^{N-1}.
\end{equation}
Indeed,  $P_0'(r)=N^N r^{N-1} e^{\frac{N}{N-1}\eta_0(r)}$ and $-\Delta_N \eta_0=N^Nf_0(\eta_0)$ in $\mathbb{R}^N$. Polar integration gives
\begin{equation}\label{eq:bubblemass}
\int_{\RR^N}N^N f_0(\eta_0(x))\md x
=\SN\lim_{r\to\infty}P_0(r)=\SN N^{N-1}=\Lambda_N\,.
\end{equation}
\begin{lemma}\label{lem:fixed}
Let~$N\geq3$. Take~$\eta_\varepsilon$ and~$\eta_0$ from~\eqref{eq:scale} and~\eqref{eq:bubble}, respectively. Define ${\tilde \eta}_\varepsilon(t)=\eta_\varepsilon(t^{\frac{N-1}{N}})$ for~$\varepsilon\geq0$. There is a unique~$\tilde{w}\in C^1_{\loc}([0,\infty))$ with~$\tilde{w}(0)=0$ satisfying the following property. 
\begin{enumerate}
\item Write~$w(r)=\tilde{w}(r^{\frac{N}{N-1}})$. For every~$T>0$ there are~$\varepsilon_T,C>0$, depending only on~$N$ and~$T$, such that for~$0<\varepsilon<\varepsilon_T$ we have~$T<R_\varepsilon$ and
\begin{equation}\label{eq:first order expansion of eta}
\|\eta_\varepsilon-\eta_0-\varepsilon w\|_{C^1([0,T])}
+\|{\tilde\eta}_\varepsilon-{\tilde\eta}_0-\varepsilon \tilde{w}\|_{C^1\left(\left[0,T^{\frac{N}{N-1}}\right]\right)}
\leq C\varepsilon^2\,.
\end{equation}
\item Define $W(r)=-(N-1)r^{N-1}(-\eta_0'(r))^{N-2} w'(r)$. Recall that $B(y)$ is given by \eqref{eq:def of f0 and B}. Then we have
\begin{equation}\label{eq:wlinear}
W'(r)=N^N r^{N-1} e^{\frac{N}{N-1}\eta_0}\left(\frac{N}{N-1}w+B(\eta_0)\right)\quad(r>0),
\quad w(0)=W(0)=0.
\end{equation}
\item
As $r\to0^+$, we have $w(r)=\frac{N-1}{2N} r^{\frac{2N}{N-1}}+O\left(r^{\frac{3N}{N-1}}\right)$.
\end{enumerate}
\end{lemma}

\begin{proof}
By changing of variables, we have
\begin{equation}\label{eq:tvolterra}
{\tilde\eta}_\varepsilon'(t)=-(N-1)\left[(N-1)\int_0^1 v^{N-2} f_\varepsilon({\tilde\eta}_\varepsilon(tv))\md v\right]^{\frac{1}{N-1}}\,,
\qquad {\tilde\eta}_\varepsilon(0)=0\,.
\end{equation}
Then ${\tilde\eta}_\varepsilon\in C^1([0,T])$ whenever $0<T<R_\varepsilon^{\frac{N}{N-1}}$. 
By \eqref{eq:AKG} and \eqref{eq:scale}, this condition is valid when $\varepsilon>0$ is sufficiently small.
Fix~$T>0$, for $\tilde\eta\in C([0,T])$, we define
\[J_\varepsilon(\tilde\eta)(t)=(N-1)\int_0^1 v^{N-2} f_\varepsilon(\tilde\eta(tv))\md v.
\]
 For~$\|\tilde\eta-\tilde\eta_0\|_{C([0,T])}<1$ and~$|\varepsilon|(\|\tilde\eta_0\|_{C([0,T])}+1)<1/2$, we have~$1+\varepsilon \tilde\eta(tv)\geq1/2$ and a $C^2$ map~$(\varepsilon,\tilde\eta)\mapsto J_\varepsilon(\tilde\eta)$ into~$C([0,T])$. Since~$J_0(\tilde{\eta}_0)(t)=(1+t)^{-(N-1)}$, continuity gives a neighborhood of~$(0,\tilde{\eta}_0)$ on which~$\min_{[0,T]}J_\varepsilon(\tilde\eta)\geq(1+T)^{-(N-1)}/2$. Hence
\begin{equation*}
\mathcal T_\varepsilon(\tilde\eta)(t)=-(N-1)\int_0^t \left(J_\varepsilon(\tilde\eta)(s)\right)^{\frac{1}{N-1}}\md s
\end{equation*}
is $C^2$ from some neighborhood of $(0,\,\tilde{\eta}_0)$ to $C^1([0,T])$.
At $(0,\tilde{\eta}_0)$ the derivative is
\begin{equation*}
(D_{\tilde\eta}\mathcal T_0(\tilde{\eta}_0)\xi)(t)=-N\int_0^t(1+s)^{N-2}
 \int_0^1 \frac{v^{N-2}\xi(sv)}{(1+sv)^N}\md v\md s\,.
\end{equation*}
Thus~$|(D_{\tilde\eta}\mathcal T_0(\tilde{\eta}_0)\xi)(t)|\leq C\int_0^t\|\xi\|_{C([0,s])}\md s$ for~$0\leq t\leq T$. By induction, we have\[\|(D_{\tilde\eta}\mathcal T_0({\tilde\eta}_0))^j\|_{\mathcal (C([0,T]))^*}\leq(CT)^j/j!.\] Then~$\sum_{j=0}^{\infty}(D_{\tilde\eta}\mathcal T_0(\tilde{\eta}_0))^j$ is a bounded inverse for~$I-D_{\tilde\eta}\mathcal T_0({\tilde{\eta}}_0)$ on~$C([0,T])$. Together with~$\tilde{\eta}_0=\mathcal T_0(\tilde{\eta}_0)$, the implicit function theorem~\cite[\S~15.1]{Deimling} applied to~$I-\mathcal T_\varepsilon$ gives a~$C^2$ curve~$ {\hat{\eta}}_\varepsilon$ in~$C([0,T])$ through~$\tilde{\eta}_0$. The identity~$\hat{\eta}_\varepsilon=\mathcal T_\varepsilon(\hat{\eta}_\varepsilon)$ shows that $\hat{\eta}_\varepsilon$ is a~$C^2$ curve in~$C^1([0,T])$.

The implicit function theorem provides a first-order expansion with respect to $\varepsilon$. However, prior to this, we must verify that this curve $\hat{\eta}_\varepsilon$ coincides with our solution $\tilde{\eta}_\varepsilon$.
Since both $\hat{\eta}_\varepsilon$ and $\tilde{\eta}_\varepsilon$ satisfy $\tilde{\eta}=\mathcal{T}_\varepsilon(\tilde{\eta})$, for $t\in [0,T]$, we have
\begin{align*}
    \left|\hat{\eta}_\varepsilon'(t)-\tilde{\eta}_{\varepsilon}'(t)\right|&=(N-1)\left|\left(J_\varepsilon(\hat{\eta}_\varepsilon)(t)\right)^{\frac{1}{N-1}}-\left(J_\varepsilon(\tilde{\eta}_\varepsilon)(t)\right)^{\frac{1}{N-1}}\right|\leq C\max_{[0,t]}\left|\hat{\eta}_\varepsilon-\tilde{\eta}_{\varepsilon}\right|.
\end{align*}
By Gronwall's inequality, we have $\hat{\eta}_\varepsilon-\tilde{\eta}_{\varepsilon}=0$ for all $t\in[0,T]$.

Now, define $\tilde{w}=\partial_\varepsilon|_{\varepsilon=0}\tilde {\eta}_\varepsilon$. For $t\in[0,T]$, we have
\begin{align*}
    \tilde{\eta}_{\varepsilon}(t)-\tilde{\eta}_0(t)=\int^\varepsilon_0 \frac{\partial}{\partial\tau}\tilde{\eta}_{\tau}(t)\md \tau&=\int_0^\varepsilon\left[\tilde{w}(t)+\int^\tau_0\frac{\partial^2}{\partial^2s}\tilde{\eta}_s(t)\md s\right]\md \tau\\
    &=\varepsilon\tilde{w}(t)+\int^\varepsilon_0 (\varepsilon-s)\frac{\partial^2}{\partial^2s}\tilde{\eta}_s(t)\md s.
\end{align*}
From this estimate, by changing of variables, we deduce~\eqref{eq:first order expansion of eta} with $w(r)=\frac{\partial}{\partial\varepsilon}|_{\varepsilon=0}\eta_\varepsilon(r)$.

Next, consider the equation for $\eta_\varepsilon$:
\begin{equation*}
    r^{N-1}(-\eta_{\varepsilon}'(r))^{N-1}=N^N\int_0^rs^{N-1}f_{\varepsilon}(\eta_{\varepsilon}(s))\md s.
\end{equation*}
Differentiate at~$\varepsilon=0$, we obtain:
\begin{equation*}
W(r)=N^N\int_0^r s^{N-1} e^{\frac{N}{N-1}\eta_0(s)}
\left(\frac{N}{N-1}w(s)+B(\eta_0(s))\right)\md s\,.
\end{equation*}
Thus, $W(0)=0$ and~\eqref{eq:wlinear} holds.

Finally, we present the asymptotic expansion of $w$.
By differentiating~\eqref{eq:tvolterra} at $\varepsilon=0$, we have
\begin{equation*}
\tilde{w}'(t)=-(N-1)(1+t)^{N-2}\int_0^1 \frac{v^{N-2}}{(1+tv)^N}
\bigl(\frac{N}{N-1}\tilde{w}(tv)+B(\tilde{\eta}_0(tv))\bigr)\md v\,.
\end{equation*}
Since $\tilde{w}(0)=B(0)=0$, we have $\tilde{w}'(0)=0$ and $\tilde{w}(tv)=o(t)$ uniformly for $v\in[0,1]$. By $B(\tilde{\eta}_0(tv))=-tv+O(t^2)$ and $(1+t)^{N-2}(1+tv)^{-N}=1+O(t)$ as $t\to0^+$, we have ~$\tilde{w}'(t)=O(t)$ and~$\tilde{w}(t)=O(t^2)$. Inserting this bound in the expression of $\tilde{w}'$ above, there holds~$\tilde{w}'(t)=((N-1)/N)t+O(t^2)$. Thus~$\tilde{w}(t)=(N-1) t^2/(2N)+O(t^3)$, as required. Take $t=r^{\frac{N}{N-1}}$, we obtain $w(r)=\frac{N-1}{2N} r^{\frac{2N}{N-1}}+O\left(r^{\frac{3N}{N-1}}\right)$.
\end{proof}

We now study the first variation $w$ as the radius tends to infinity. We use the logarithmic
coordinate $\ell=\log(1+r^{\frac{N}{N-1}})$, in which $\eta_0=-(N-1)\ell$.
We also set $x=1-e^{-\ell}$, so that $P_0=N^{N-1} x^{N-1}$. Denote 
\begin{equation}\label{eq:def of p}
p(r)=N^{-(N-1)}W(r) ,\qquad k(\ell)=(N-1)x^{N-2}e^{-\ell}.
\end{equation}
 In what follows, when differentiating with respect to $\ell$, we will treat $w$ and $p$ as functions of $\ell$.
 That is, we set $\hat w(\ell)=w(r(\ell))$ and $\hat p(\ell)=p(r(\ell))$.
By~\eqref{eq:wlinear}, we have
\begin{equation}\label{eq:wellsystem}
 {\hat w}'(\ell)=-(x(\ell))^{-{(N-1)}}{\hat p}(\ell),\quad
 {\hat p}'(\ell)=k(\ell)\left(\frac{N}{N-1}{\hat w}(\ell)-\ell+\frac N2\ell^2\right)
\qquad(\ell>0)\,.
\end{equation}

\begin{lemma}\label{lem:wflux}
Let~$N\geq3$ and let~$w,W$ be as in Lemma~\ref{lem:fixed}. With~$\ell=\log(1+r^{\frac{N}{N-1}})$, there exists~$\mathfrak c_N\in\RR$ such that, as~$r\to\infty$,
\begin{align*}
W(r)&=N^{N-1} (N-1)H_{N-1}+O\bigl(e^{-\ell}\ell^2\bigr)\,,\\
w(r)&=H_{N-1}\eta_0(r)+\mathfrak c_N+O\bigl(e^{-\ell}\ell^2\bigr)\,.
\end{align*}
 In particular, there is~$r_*(N)>0$ such that~$w(r)<0$ for~$r\geq r_*(N)$.
\end{lemma}

\begin{proof}
For~$\ell\geq1$, by~\eqref{eq:wellsystem}, we have:
\begin{align*}
|\hat w(\ell)|&\leq C+C\int_1^\ell |\hat p(t)|\md t\,,\\
|\hat p(\ell)|&\leq C+C\int_1^\ell e^{-t}|\hat w(t)|\md t\leq C+C\int_1^\ell e^{-t}|\hat p(t)|\md t \,.
\end{align*}
 Gronwall's inequality gives~$p=O(1)$ and hence~$w=O(\ell)$ as $\ell\to+\infty$.

It follows from~\eqref{eq:wellsystem} that~$\hat p'(\ell)=O(e^{-\ell}\ell^2)$. Since~$\int_1^\infty e^{-t}t^2\md t<\infty$, $\hat p$ has a finite limit~$\hat{p}_\infty$ as $\ell\to+\infty$, with~$\hat{p}(\ell)-\hat{p}_\infty=O(e^{-\ell}\ell^2)$. Since ~$x^{-(N-1)}=1+O(e^{-\ell})$, by the first equation in~\eqref{eq:wellsystem}, we have~$\hat w'(\ell)+\hat{p}_\infty=O(e^{-\ell}\ell^2)$. Thus the limit below exists:
\begin{equation*}
    \mathfrak c_N\coloneqq \lim_{\ell\to+\infty}(\hat w(\ell)+\hat{p}_{\infty}\ell).
\end{equation*}
It follows that~$\hat w(\ell)=-{\hat p}_\infty\ell+\mathfrak c_N+O(e^{-\ell}\ell^2)$.
Therefore, to prove this lemma, it suffices to determine $\hat{p}_{\infty}$. We denote \(p_\infty=\lim_{r\to\infty}p(r)=\lim_{\ell\to\infty}\hat p(\ell)=\hat p_{\infty}\).

 Notice that~$\left[\eta_0(\alpha r)+(N-1)\log\alpha\right]$ solves~$-\Delta_N\eta=N^N e^{\frac{N}{N-1}\eta}$ on~$\RR^N$ for~$\alpha>0$. Differentiating at~$\alpha=1$, then~$z(r)\coloneqq r\eta_0'(r)+N-1=N-1-Nx(r)$ satisfies:
\begin{equation*}
    \left\{
    \begin{aligned}
        Z(r)&\coloneqq -(N-1)r^{N-1}(-\eta_0'(r))^{N-2} z'(r)=N^N x^{N-1}(1-x),\\
Z'(r)&=\frac{N^{N+1}}{N-1}r^{N-1}e^{\frac{N}{N-1}\eta_0(r)}z(r).
    \end{aligned}
    \right.
\end{equation*}
 It follows that~$z'(r)W(r)=w'(r)Z(r)$. Together with~\eqref{eq:wlinear}, we obtain 
\begin{equation}\label{eq:wronskian}
(zW-wZ)'(r)=z(r)N^N r^{N-1} e^{\frac{N}{N-1}\eta_0(r)}B(\eta_0(r))\,.
\end{equation}
When $r\to0^+$, $z\to (N-1)$ and~$Z=O(r^N)$. And $W=O(r^{N+\frac{N}{N-1}})$ by~\eqref{eq:wlinear}. Thus \[zW-wZ\to0 \quad\text{ as } r\to0^+.\] When $r\to+\infty$, $z\to-1$ and~$Z=O(r^{\frac{-N}{N-1}})$. With~$w=O(\log r)$ and~$W\to N^{N-1} p_\infty$. Then we have
\[
zW-wZ\to-N^{N-1} p_\infty\quad\text{ as }r\to+\infty.
\]
Integrating both sides of~\eqref{eq:wronskian}, with $x=1-e^{-\ell}=\frac{r^{\frac{N}{N-1}}}{1+r^{\frac{N}{N-1}}}$, we obtain
\begin{align*}
-N^{N-1}p_\infty&=N^N \int_0^{+\infty}r^{N-1} e^{\frac{N}{N-1}\eta_0(r)}z(r)B(\eta_0(r))\md r\\
&=N^{N-1}(N-1)\int_0^1 (N-1-Nx)x^{N-2}\left(-L(x)+\frac N2 L^2(x)\right)\md x\,,
\end{align*}
where $L(x)=-\log(1-x)$. Finally, we only need to compute these integrals.
For integers~$j\geq1$, write~$H_j=\sum_{i=1}^j i^{-1}$ and $H_j^{(2)}=\sum_{i=1}^j i^{-2}$. We claim that
\begin{equation}\label{eq:betamoments}
\int_0^1 x^{j-1}L(x)\md x=\frac{H_j}{j}\,,\qquad
\int_0^1 x^{j-1}L^2(x)\md x=\frac{(H_j)^2+H_j^{(2)}}{j}\,.
\end{equation}
Indeed, repeating integration by parts, for~$c>-1$, we have
\begin{equation*}
I_j(c)=\int_0^1 x^{j-1}(1-x)^c\md x=\frac{(j-1)!}{\prod_{i=1}^j(c+i)}\,.
\end{equation*}
The two integrals in~\eqref{eq:betamoments} are~$-I_j'(0)$ and~$I_j''(0)$, respectively. The product formula gives~$I_j(0)=1/j$, $(\log I_j)'(0)=-H_j$ and~$(\log I_j)''(0)=H_j^{(2)}$, which proves~\eqref{eq:betamoments}.

Applying~\eqref{eq:betamoments} with~$j=N-1,N$, we have 
\begin{align*}
-\frac{p_\infty}{N-1}
&=-H_{N-1}+H_N+\frac N2\bigl(H_{N-1}^2+H_{N-1}^{(2)}-H_N^2-H_N^{(2)}\bigr)\\
&=\frac1N+\frac N2\left(-\frac{2H_{N-1}}{N}-\frac{2}{N^2}\right)=-H_{N-1}\,.
\end{align*}
Thus~$p_\infty=(N-1)H_{N-1}$, which completes the proof.
\end{proof}

\subsection{Uniform expansion and comparison of rescaled profiles}\label{sec:moving}

The preceding subsection gives a first-order expansion of the
rescaled solution $\eta_\varepsilon$ on fixed balls. In this subsection, we extend this
expansion to the growing interval
$0\le \ell\le L_\varepsilon:=A\log(1/\varepsilon)$ for fixed $A>0$.

We employ the logarithmic coordinate $\ell(r)=\log(1+r^{\frac{N}{N-1}})$, $x(\ell)=1-e^{-\ell}$, and recall that $P_\varepsilon(r)=r^{N-1}(-\eta_\varepsilon'(r))^{N-1}$.
Write~$Q_\varepsilon(r)\coloneqq P_\varepsilon(r)/N^{N-1}$ for $\varepsilon\geq 0$. Especially, $Q_0=(x(r))^{N-1}$. Define~$A_\varepsilon(\ell,y)=e^{N\ell}f_\varepsilon(y)$ for~$1+\varepsilon y>0$. For $0<r<R_\varepsilon$, using logarithmic coordinate in the rescaled equation~\eqref{eq:etaequation}, we have
\begin{equation}\label{eq:exactell}
\frac{\md }{\md \ell}\eta_\varepsilon(r(\ell))=-\frac{N-1}{x(\ell)}{Q_\varepsilon(r(\ell))}^{\frac{1}{N-1}}\,,\qquad
\frac{\md}{\md \ell} Q_\varepsilon(r(\ell))=k(\ell) A_\varepsilon(\ell,\eta_\varepsilon)\,.
\end{equation}
The following lemma provides estimates for the function $A_\varepsilon(\ell, y)$ and the root function.
\begin{lemma}\label{lem:Taylor}
Let~$N\geq3$. There exist~$c_*,C>0$, depending only on~$N$, such that for~$\ell\geq1$, $|y+(N-1)\ell|\leq c_*$ and~$0<\varepsilon(1+\ell^2)\leq c_*$, the argument~$y$ satisfies~$1+\varepsilon y\geq1/2$ and
\begin{equation}\label{eq:Taylortwo}
\begin{aligned}
&|A_\varepsilon(\ell,y)-1|\leq C\bigl(|y+(N-1)\ell|+\varepsilon(1+\ell^2)\bigr)\,,\\
&\left|A_\varepsilon(\ell,y)-1-\frac{N}{N-1}(y+(N-1)\ell)-\varepsilon B(-(N-1)\ell)\right|\\
\leq &C\bigl((y+(N-1)\ell)^2+\varepsilon(1+\ell^2)|y+(N-1)\ell|+\varepsilon^2(1+\ell^4)\bigr)\,.
\end{aligned}
\end{equation}
For~$\ell\geq1$, $x=1-e^{-\ell}$ and~$|\delta|\leq(1-e^{-1})^{N-1}/2$, we have
\begin{equation}\label{eq:rootTaylor}
\left|-\frac {N-1}x\bigl((x^{N-1}+\delta)^{\frac{1}{N-1}}-x\bigr)+x^{-(N-1)}\delta\right|\leq C \delta^2\,.
\end{equation}
\end{lemma}

\begin{proof}
Choose~$c_*\leq\frac{1}{2N}$. Then~$|y|\leq N\ell$ and~$|\varepsilon y|\leq Nc_*\leq1/2$. Next, by expanding~$\frac{1}{N-1}\log(1+\varepsilon y)$ to first order and~$(1+\varepsilon y)^{\frac{N}{N-1}}$ to second order at~$\varepsilon y=0$, we have
\begin{align*}
\log A_\varepsilon(\ell,y)&=N\ell+\frac{1}{N-1}\log(1+\varepsilon\ell)+\frac{(1+\varepsilon y)^{\frac{N}{N-1}}-1}{\varepsilon}\\
&=N\ell+\frac{1}{N-1}\varepsilon y+O(\varepsilon^2|y|^2)+\frac{N}{N-1}y+\frac{N}{2(N-1)^2}\varepsilon y^2+O(\varepsilon^2|y|^3)\\
&=\frac{N}{N-1}(y+(N-1)\ell)+\varepsilon B(y)
 +O\bigl(\varepsilon^2(|y|^2+|y|^3)\bigr)\,.
\end{align*}
Since $|y|\leq N\ell$, we have
\begin{align*}
    |\log A_\varepsilon(\ell,y)|&\leq \frac{N}{N-1}|y+(N-1)\ell|+C(N)\varepsilon(1+\ell^2)+C(N)\varepsilon^2(1+\ell^2)^2\\
    &\leq C(N)(|y+(N-1)\ell|+\varepsilon(1+\ell^2))\\
    &\leq C(N)c_*.
\end{align*}
By Taylor's theorem, we obtain
\begin{align*}
    &|A_\varepsilon(\ell,y)-1|=|e^{\log A_\varepsilon(\ell,y)}-1|\leq C|\log A_\varepsilon(\ell,y)|\leq C(|y+(N-1)\ell|+\varepsilon(1+\ell^2)).\\
    &\left|A_\varepsilon(\ell,y)-1-\frac{N}{N-1}(y+(N-1)\ell)-\varepsilon B(-(N-1)\ell)\right|\\
    \leq&|e^{\log A_\varepsilon(\ell,y)}-1-\log A_\varepsilon(\ell,y)|+\varepsilon|B(y)-B(-(N-1)\ell)|+O(\varepsilon^2(|y|^2+|y|^3))\\
    \leq&C\left[|y+(N-1)\ell|^2+\varepsilon^2(1+\ell^4)\right]+C\left[\varepsilon(1+\ell^2)|y+(N-1)\ell|\right]+C\varepsilon^2(1+\ell^4)
\end{align*}
Therefore, both inequalities in \eqref{eq:Taylortwo} hold.
For~\eqref{eq:rootTaylor}, the argument~$\left(x^{N-1}+\delta\right)$ lies in~$[(1-e^{-1})^{N-1}/2,3/2]$. The function~$s\mapsto s^{\frac{1}{N-1}}$ has bounded second derivative on this interval. By Taylor's theorem and~$x\geq1-e^{-1}$, we obtain~\eqref{eq:rootTaylor}.
\end{proof}

To estimate $\eta_\varepsilon$ and $Q_\varepsilon$ on $[1,L_\varepsilon]$ with
constants independent of $\varepsilon$, we need the following lemma.

\begin{lemma}\label{lem:twoVolterra}
Let~$L\geq1$ and~$\Phi,\Psi$ be nonnegative continuous functions on~$[1,L]$. Fix~$a>0$ and~$M\geq0$. Suppose that for each~$t\in[1,L]$,
\begin{equation*}
\Psi(t)\leq a(1+t)+M\int_1^t \Phi(s)\md s\,,\qquad
\Phi(t)\leq a+M\int_1^t e^{-s}\Psi(s)\md s\,.
\end{equation*}
Then~$\Phi(t)\leq C_M a$ and~$\Psi(t)\leq C_M a(1+t)$ on~$[1,L]$, where~$C_M$ depends only on~$M$.
\end{lemma}

\begin{proof}
By direct computation, we have
\begin{align*}
\Phi(t)&\leq a+M\int_1^te^{-s}\left[a(1+s)+M\int_1^s\Phi(v)\md v\right]\md s \\
&\leq (1+3Me^{-1})a+M^2\int_1^t e^{-v}\Phi(v)\md v\,.
\end{align*}
Here we use~$\int_1^\infty e^{-s}(1+s)\md s=3e^{-1}$. By Gronwall's inequality, we have~$\Phi(t)\leq C_M a$ uniformly in~$[1,L]$. Hence $\Psi(t)\leq C_M a(1+t)$.
\end{proof}

\begin{lemma}\label{lem:moving}
Let~$N\geq3$, and let~$\eta_\varepsilon$ be defined by~\eqref{eq:scale} with~$\varepsilon=\mu^{-\frac{N}{N-1}}$. And $p$ is defined by~\eqref{eq:def of p}. Fix~$A>0$ and set~$L_\varepsilon=A\log(1/\varepsilon)$. There exist~$\varepsilon_A,C_A>0$, depending only on~$N$ and~$A$, such that for~$0<\varepsilon<\varepsilon_A$, we have~$1+\varepsilon\eta_\varepsilon>0$ on~$[0,L_\varepsilon]$, and throughout this interval,
\begin{equation}\label{eq:moving}
\begin{aligned}
|\eta_\varepsilon(r(\ell))-\eta_0(r(\ell))-\varepsilon w(r(\ell))|&\leq C_A\varepsilon^2(1+\ell)\,,\\
|Q_\varepsilon(r(\ell))-Q_0(r(\ell))-\varepsilon p(r(\ell))|&\leq C_A\varepsilon^2\,.
\end{aligned}
\end{equation}
\end{lemma}

\begin{proof}
By~\eqref{eq:AKG} and~\eqref{eq:scale}, $R_\varepsilon^N=N^{-N}(\lambda_\mu/\varepsilon)e^{1/\varepsilon}$ and~$\log(1+R_\varepsilon^{\frac{N}{N-1}})=\frac{1}{\varepsilon(N-1)}+O(1)$. Thus for all sufficiently small~$\varepsilon>0$ we have~$1<L_\varepsilon<\log(1+R_\varepsilon^{\frac{N}{N-1}})$.

Firstly, for~$0\leq\ell\leq1$, Lemma~\ref{lem:fixed} gives the~$C^1$ expansion in~$r$ on~$[0,(e-1)^{\frac{N-1}{N}}]$. 
Since $P_\varepsilon(r)=r^{N-1}(-\eta_\varepsilon'(r))^{N-1}$, by Taylor expansion of~$s\mapsto r^{N-1}(-s)^{N-1}$ at~$s=\eta_0'$, we have~$Q_\varepsilon=Q_0+\varepsilon p+O(\varepsilon^2)$. Thus ~\eqref{eq:moving} holds for~$\ell\in[0,1]$.

Secondly, we deal with $\ell\in[1,L_\varepsilon]$.
Note that for $\ell=1$, there holds\[|\eta_\varepsilon(r(1))-\eta_0(r(1))|+|Q_\varepsilon(r(1))-Q_0(r(1))|\leq C_1\varepsilon.\]
Let $c_*$ be the constant given by Lemma~\ref{lem:Taylor}. Choose~$0<\delta_0\leq\min\{c_*,(1-e^{-1})^{N-1}/2\}$ and take~$\varepsilon$ small enough that~$\varepsilon(1+L_\varepsilon^2)\leq c_*$ and~$C_1\varepsilon<\delta_0/4$. Let~$T$ be the largest point in~$[1,L_\varepsilon]$ such that
\[|\eta_\varepsilon(r(\ell))-\eta_0(r(\ell))|\leq\delta_0,\qquad|Q_\varepsilon(r(\ell))-Q_0(r(\ell))|\leq\delta_0\qquad\text{for }\ell\in[1,T].\]
 This interval is nontrivial by continuity, and Lemma~\ref{lem:Taylor} applies on it. We will show that this maximal interval is precisely $[1,L_\varepsilon]$. In fact, for~$1\leq\ell\leq T$, we have
 \begin{align*}
     \frac{\md}{\md\ell}\left[\eta_\varepsilon(r(\ell))-\eta_0(r(\ell))\right]&=-\frac{N-1}{x(\ell)}\left[(Q_\varepsilon(r(\ell)))^{\frac{1}{N-1}}-x(\ell)\right],\\
     \frac{\md}{\md\ell}\left[Q_\varepsilon(r(\ell))-Q_0(r(\ell))\right]&=k(\ell)\left[A_\varepsilon(\ell,\eta_0(r(\ell)))-1\right].
 \end{align*}
 By Lemma~\ref{lem:Taylor}, we have
\begin{align*}
|\eta_\varepsilon(r(\ell))-\eta_0(r(\ell))|&\leq C\varepsilon+C\int_1^\ell |Q_\varepsilon(r(s))-Q_0(r(s))|\md s\,,
\\
 |Q_\varepsilon(r(\ell))-Q_0(r(\ell))|&\leq C\varepsilon+C\int_1^\ell e^{-s}|\eta_\varepsilon(r(s))-\eta_0(r(s))|\md s\,.
\end{align*}
Hence, by Lemma~\ref{lem:twoVolterra}, for $\ell\in[1,T]$, we have
\begin{equation}\label{eq:firstmoving}
|\eta_\varepsilon(r(\ell))-\eta_0(r(\ell))|\leq \bar C\varepsilon(1+\ell)\,,\qquad |Q_\varepsilon(r(\ell))-Q_0(r(\ell))|\leq \bar C\varepsilon\,.
\end{equation}
Take~$\varepsilon$ small enough that~$\bar C\varepsilon(1+L_\varepsilon)<\delta_0/2$. Thus, by continuity of these functions and maximality of $T$, we have~$T=L_\varepsilon$, so~\eqref{eq:firstmoving} holds on~$[1, L_\varepsilon]$.

By Lemma~\ref{lem:Taylor}.
\begin{align}
     &\frac{\md}{\md\ell}\left[\eta_\varepsilon(r(\ell))-\eta_0(r(\ell))-\varepsilon w(r(\ell))\right]\nonumber\\
     =&-(x(\ell))^{-(N-1)}(Q_\varepsilon(r(\ell))-Q_0(r(\ell))-\varepsilon p(r(\ell)))+O(\varepsilon^2),\label{eq:moving-error}\\
     &\frac{\md}{\md\ell}\left[Q_\varepsilon(r(\ell))-Q_0(r(\ell))-\varepsilon p(r(\ell))\right]\nonumber\\
     =&k(\ell)\left[\frac{N}{N-1}\left(\eta_\varepsilon(r(\ell))-\eta_0(r(\ell))-\varepsilon w(r(\ell))\right)+O(\varepsilon^2(1+\ell^4))\right].
 \end{align}
Integrating from 1 to $\ell$, we obtain
\begin{align*}
|\eta_\varepsilon(r(\ell))-\eta_0(r(\ell))-\varepsilon w(r(\ell))|&\leq C\varepsilon^2\ell+C\int_1^\ell |Q_\varepsilon(r(s))-Q_0(r(s))-\varepsilon p(r(s))|\md s\,,
\\
 |Q_\varepsilon(r(\ell))-Q_0(r(\ell))-\varepsilon p(r(\ell))|&\leq C\varepsilon^2+C\int_1^\ell e^{-s}|\eta_\varepsilon(r(s))-\eta_0(r(s))-\varepsilon w(r(s))|\md s\,.
\end{align*}
Hence, by Lemma~\ref{lem:twoVolterra},
we obtain that~\eqref{eq:moving} on~$[1,L_\varepsilon]$, which completes the proof of this lemma.
\end{proof}

\begin{proposition}\label{prop:outer}
Let~$N\geq3$, and let~$\eta_\varepsilon,R_\varepsilon$ be defined by~\eqref{eq:scale} with~$\varepsilon=\mu^{-{\frac{N}{N-1}}}$. There exists~$R_*>1$ depending only on~$N$ such that, for all sufficiently large~$\mu$,
\begin{equation}\label{eq:outer}
\eta_\varepsilon(r)\leq\eta_0(r)\qquad (R_*\leq r\leq R_\varepsilon)\,.
\end{equation}
\end{proposition}

\begin{proof}
By Lemma~\ref{lem:wflux}, $w(r(\ell))/\ell\to-(N-1)H_{N-1}$. Choose~$\ell_*\geq1$ depending only on~$N$ so that~$w(r(\ell))\leq-c(1+\ell)$ for~$\ell\geq\ell_*$, with~$c=(N-1)H_{N-1}/4$. Fix~$A>1$. Choose $\varepsilon_A$ given by Lemma~\ref{lem:moving}, for~$0<\varepsilon<\varepsilon_A$ with~$L_\varepsilon\geq\ell_*$ and~$C_A\varepsilon\leq c/2$, \eqref{eq:moving} gives~$\eta_\varepsilon(r(\ell))-\eta_0(r(\ell))\leq-c\varepsilon(1+\ell)/2$ on~$[\ell_*,L_\varepsilon]$. This interval corresponds to
\begin{equation*}
    R_*\coloneqq (e^{\ell_*}-1)^{\frac{N-1}{N}}\leq r\leq (e^{L_\varepsilon
    }-1)^{\frac{N-1}{N}}.
\end{equation*}
Therefore, it remains to consider the interval $(e^{L_\varepsilon
    }-1)^{\frac{N-1}{N}}\leq r\leq R_\varepsilon$. By Lemma~\ref{lem:wflux} and Lemma~\ref{lem:moving},
at~$\ell=L_\varepsilon$, we have
\begin{align*}
    Q_\varepsilon(r(L_\varepsilon))&=(x(L_\varepsilon))^{N-1}+\varepsilon p(L_\varepsilon)+O(\varepsilon^2)\\
    &=1+O(e^{-L_\varepsilon})+\varepsilon(N-1)H_{N-1}+O(\varepsilon e^{-L_\varepsilon}(1+L_\varepsilon^2))+O(\varepsilon^2)\\
    &=1+\varepsilon (N-1)H_{N-1}+o(\varepsilon).
\end{align*}
Thus~$Q_\varepsilon(r(L_\varepsilon))>1$ for small~$\varepsilon$. 
That is, $P_\varepsilon((e^{L_\varepsilon
    }-1)^{\frac{N-1}{N}})>N^{N-1}$. Notice that
    \begin{align*}
        P_\varepsilon'(r)&=N^N r^{N-1}f_\varepsilon(\eta_\varepsilon(r))\geq0,\quad
        P_\varepsilon(r)\geq P_\varepsilon((e^{L_\varepsilon
    }-1)^{\frac{N-1}{N}})>N^{N-1},
    \end{align*}
for $(e^{L_\varepsilon
    }-1)^{\frac{N-1}{N}}\leq r\leq R_\varepsilon$.
It follows that
\begin{align*}
    \eta_\varepsilon'(r)=\left(\frac{P_\varepsilon(r)}{r^{N-1}}\right)^{\frac{1}{N-1}}\leq -\frac{N}{r}\leq -\frac{Nr^{\frac{N}{N-1}}}{1+r^{\frac{N}{N-1}}}=\eta_0'(r).
\end{align*}
Hence, $\eta_\varepsilon(r)-\eta_0(r)\leq \eta_\varepsilon((e^{L_\varepsilon
    }-1)^{\frac{N-1}{N}})-\eta_0((e^{L_\varepsilon
    }-1)^{\frac{N-1}{N}})<0$ for $(e^{L_\varepsilon
    }-1)^{\frac{N-1}{N}}<r\leq R_\varepsilon$.
\end{proof}

\section{Dirichlet energy expansion}\label{sec:mass}

We take the solution pairs $(\lambda_\mu,U_\mu)$ in~\eqref{eq:shoot} and set~$\varepsilon=\mu^{-{\frac{N}{N-1}}}$. We compute $\En(U_\mu)$ by \eqref{eq:energyid}. We will split this integral into three parts. By Proposition~\ref{prop:inner}, the inner ball contributes~$\Lambda_N+O_A(\varepsilon^2)$, and~$O_A(\varepsilon^2)=o(\varepsilon^{\frac{N}{N-1}})$. By Lemma~\ref{lem:neck}, the intermediate annulus has mass~$o(\varepsilon^{\frac{N}{N-1}})$. And the outer annulus has mass of order~$\varepsilon^{\frac{N}{N-1}}$, which is considered in Lemma~\ref{lem:outermass}.

\subsection{First-order cancellation in the inner ball}
 In the logarithmic coordinates introduced above, for~$0\leq\ell\leq\log(1+R_\varepsilon^{\frac{N}{N-1}})$, we set~$r(\ell)=(e^\ell-1)^{\frac{N-1}{N}}$.
\begin{proposition}\label{prop:inner}
Assume~$N\geq3$. For the pairs~$(\lambda_\mu,U_\mu)$ in~\eqref{eq:shoot}, with~$\varepsilon=\mu^{-{\frac{N}{N-1}}}$. Fix~$A>2$, define~$L_\varepsilon=A\log(1/\varepsilon)$ and~$a_\mu=r_\mu(e^{L_\varepsilon}-1)^{\frac{N-1}{N}}$. Then~$a_\mu\in(0,1)$ for large~$\mu$, and
\begin{equation}\label{eq:innermass}
I_{in}\coloneqq\int_{B_{a_\mu}}\lambda_\mu U_\mu^{\frac{N}{N-1}} e^{U_\mu^{\frac{N}{N-1}}}\md x=\Lambda_N+O_A(\varepsilon^2)\,.
\end{equation}
\end{proposition}
\begin{proof}
By Lemma~\ref{lem:moving}, we have~$1<L_\varepsilon<\log(1+R_\varepsilon^\frac{N}{N-1})$ for large~$\mu$, and hence~$0<a_\mu<1$. 
\begin{align*}
    I_{in}&=\lambda_\mu \sigma_{N-1}\int_0^{a_\mu}s^{N-1}U^{\frac{N}{N-1}}_\mu(s) e^{U^{\frac{N}{N-1}}_\mu(s)}\md s\\
    &=\lambda_\mu\sigma_{N-1}\int_0^{(e^{L_\varepsilon}-1)^{\frac{N-1}{N}}}r_\mu^Nr^{N-1}U_\mu^{\frac{N}{N-1}}(r_\mu r)e^{U_{\mu}^{\frac{N}{N-1}}(r_\mu r)}\md r\\
    &=N^N\sigma_{N-1}\int_0^{(e^{L_\varepsilon}-1)^{\frac{N-1}{N}}}r^{N-1}(1+\varepsilon\eta_\varepsilon(r))^{\frac{N}{N-1}}\exp\left\{\frac{(1+\varepsilon\eta_\varepsilon(r))^{\frac{N}{N-1}}-1}{\varepsilon}\right\}\md r\\
    &=\Lambda_N\int_0^{L_\varepsilon
    }(1+\varepsilon\eta_\varepsilon(r(\ell)))\frac{\md}{\md \ell}Q_\varepsilon(r(\ell))\md \ell\\
    &=\Lambda_N\int_0^{L_\varepsilon
    }(1+\varepsilon\eta_\varepsilon(r(\ell))) k(\ell)A_\varepsilon(\ell,\eta_\varepsilon(r(\ell)))\md \ell.
\end{align*}

First, consider~$\ell\in[1,L_\varepsilon]$. 
By Lemma~\ref{lem:moving}, 
\begin{equation*}
    \eta_{\varepsilon}(r(\ell))=\eta_0(r(\ell))+\varepsilon w(r(\ell))+O(\varepsilon^2(1+\ell)),\quad\text{with }\eta_0(r(\ell))=-(N-1)\ell.
\end{equation*}
Moreover, by Lemma~\ref{lem:Taylor} and Lemma~\ref{lem:moving}, for $\ell\in[1,L_\varepsilon]$, we have
\begin{align*}
    A_\varepsilon(\ell,\eta_\varepsilon(r(\ell)))&=1+\frac{N}{N-1}(\eta_\varepsilon(r(\ell))-\eta_0(r(\ell)))+\varepsilon B(\eta_0(r(\ell)))+O(\varepsilon^2(1+\ell^4))\\
    &=1+\varepsilon\left(\frac{N}{N-1}w(r(\ell))+B(\eta_0(r(\ell)))\right)+O(\varepsilon^2(1+\ell^4))
\end{align*}
By Lemma~\ref{lem:wflux}, we have $w(r(\ell))=O(\ell)$, and hence 
\begin{align*}
1+\varepsilon\eta_\varepsilon(r(\ell))&=1+\varepsilon\eta_0(r(\ell))+O(\varepsilon^2(1+\ell)).
\end{align*}
It follows that
\begin{align*}
&\left(1+\varepsilon\eta_\varepsilon(r(\ell))\right)A_\varepsilon(\ell,\eta_\varepsilon(r(\ell)))\\
=&1+\varepsilon\left[\frac{N}{N-1}w(r(\ell))+B(\eta_0(r(\ell)))+\eta_0(r(\ell))\right]+O(\varepsilon^2(1+\ell^4))
\end{align*}
Second, we consider the interval $[0,1]$. By Lemma~\ref{lem:fixed}, we have
\[
\eta_{\varepsilon}(r(\ell))-\eta_0(r(\ell))-\varepsilon w(r(\ell))=O(\varepsilon^2).
\]
Thus, there holds:
\begin{align*}
\log A_\varepsilon(\ell,\eta_\varepsilon(r(\ell)))&=    N\ell+\frac{1}{N-1}\log(1+\varepsilon \eta_\varepsilon(r(\ell)))+\frac{1}{\varepsilon
}\left((1+\varepsilon\eta_\varepsilon(r(\ell)))^{\frac{N}{N-1}}-1\right)\\
&=N\ell+\frac{N}{N-1}\eta_\varepsilon(r(\ell))+\varepsilon B(\eta_\varepsilon(r(\ell)))+O(\varepsilon^2)\\
&=\varepsilon \frac{N}{N-1}w(r(\ell))+\varepsilon B(\eta_0(r(\ell)))+O(\varepsilon^2),\\
A_\varepsilon(\ell,\eta_\varepsilon(r(\ell)))&=1+\varepsilon \frac{N}{N-1}w(r(\ell))+\varepsilon B(\eta_0(r(\ell)))+O(\varepsilon^2).
\end{align*}
Hence,
\begin{align*}
    &\left(1+\varepsilon\eta_\varepsilon(r(\ell))\right)A_\varepsilon(\ell,\eta_\varepsilon(r(\ell)))\\
    =&1+\varepsilon\left[\frac{N}{N-1}w(r(\ell))+B(\eta_0(r(\ell)))+\eta_0(r(\ell))\right]+O(\varepsilon^2).
\end{align*}
Combining the estimates in $[1,L_\varepsilon]$ and $[0,1]$, we get:
\begin{align*}
    \frac{I_{in}}{\Lambda_N}=\int_0^{L_\varepsilon}&k(\ell)(1+O(\varepsilon^2(1+\ell^4)))\md\ell\\
    &+\int_0^{L_\varepsilon}\varepsilon k(\ell)\left[\frac{N}{N-1}w(r(\ell))+B(\eta_0(r(\ell)))+\eta_0(r(\ell))\right]\md \ell.
\end{align*}
Notice that $k(\ell)=(N-1)x^{N-2}(\ell)e^{-\ell}=\frac{\md}{\md \ell}Q_0(r(\ell))$ and $0\leq k(\ell)\leq (N-1)e^{-\ell}$. We have
\begin{align*}
    \int_0^\infty k(\ell)\md\ell&=\lim_{\ell\to\infty}Q_0(r(\ell))=1,\\
    \int_0^\infty k(\ell)\left(\frac{N}{N-1}w(r(\ell))+B(\eta_0(r(\ell)))\right)\md\ell&=\int_0^\infty \frac{\md}{\md \ell}p(r(\ell))\md\ell=p_\infty=(N-1)H_{N-1},\\
    \int_0^{\infty}k(\ell)\eta_0(r(\ell))\md\ell&=\int_0^\infty (N-1)x^{N-2}(\ell)e^{-\ell}\cdot(-(N-1)\ell)\md\ell\\
    &=(N-1)^2\int_0^1 x^{N-2}\log(1-x)\md x\\
    &=-(N-1)H_{N-1}.
\end{align*}
By direct computation, we have ${I_{in}}/{\Lambda_N}=1+O(\varepsilon^2)$.
\end{proof}

\subsection{Logarithmic limit and the integral outside a shrinking ball}

\begin{lemma}\label{lem:physical}
Assume~$N\geq3$ and define~$D_\mu=-\mu^{\frac{1}{N-1}}U_\mu'(1)$ as in Lemma~\ref{lem:AKG}. Then for each~$a\in(0,1)$, as~$\mu\to\infty$, we have
\begin{equation}\label{eq:physical}
\mu^{\frac{1}{N-1}}U_\mu(r)\to N\log(1/r)\qquad\text{in }C^1([a,1])\,.
\end{equation}
Moreover, $0\leq \mu^{\frac{1}{N-1}}U_\mu(r)\leq D_\mu\log(1/r)$ for every~$\mu>0$ and~$0<r\leq1$.
\end{lemma}

\begin{proof}
By differentiating~\eqref{eq:scale}, we get
\begin{equation}\label{eq:physicalflux}
P_\varepsilon(s/r_\mu)=\mu s^{N-1}[-U_\mu'(s)]^{N-1}
\qquad(0<s\leq1)\,.
\end{equation}
By~\eqref{eq:physicalflux}, we have~$P_\varepsilon(R_\varepsilon)=D_\mu^{N-1}$ at~$s=1$. By~\eqref{eq:etaequation}, $P_\varepsilon$ is nondecreasing. Hence, for $0<s\leq1$ and $\mu>0$,
\begin{align*}
    s^{N-1}\left[-\mu^{\frac{1}{N-1}}U_\mu'(s)\right]^{N-1}&=P_\varepsilon(s/r_\mu)\leq P_\varepsilon(R_\varepsilon)=D_\mu^{N-1},\\
0&\leq -\mu^{\frac{1}{N-1}}U_\mu'(s)\leq D_\mu/s,\\
0&\leq \mu^{\frac{1}{N-1}}U_\mu(s)=-\int_s^1\mu^{\frac{1}{N-1}}U'_\mu(t)\md t\leq D_\mu\log(1/s).
\end{align*}
Next, we prove the $C^1$-convergence. Fix $R>0$. Since $r_\mu\to0$ as $\mu\to+\infty$, for large $\mu$, we have
\[
Rr_\mu<a\le s\le1,\qquad
P_\varepsilon(R)\le P_\varepsilon(s/r_\mu)\le D_\mu^{N-1}.
\]
It follows that
\[
\limsup_{\mu\to\infty}\ \sup_{s\in[a,1]}
\bigl|P_\varepsilon(s/r_\mu)-N^{N-1}\bigr|
\le N^{N-1}-P_0(R).
\]
Now, let $R\to\infty$, we have $P_\varepsilon(s/r_\mu)\to N^{N-1}$ uniformly for $s\in[a,1]$. By~\eqref{eq:physicalflux}, we have 
\[
\sup_{s\in[a,1]}\left|\mu^{\frac{1}{N-1}}U_\mu'(s)+\frac{N}{s}\right|\to0\qquad\text{as }\mu\to\infty.
\]
By integration, we have $\mu^{\frac{1}{N-1}}U_\mu(r)\to N\log(1/r)$ in $C^1[a,1]$.
\end{proof}

Fix~$\delta$ satisfying
\begin{equation}\label{eq:delta}
0<\delta<\frac1{2N}\,,\qquad (2N)^{\frac{N}{N-1}}\delta^{\frac{1}{N-1}}<\frac N2\,,
\end{equation}

\begin{lemma}\label{lem:outermass}
Assume~$N\geq3$ and~$\varepsilon=\mu^{-\frac{N}{N-1}}$, fix~$\delta$ as in~\eqref{eq:delta}. Then as~$\mu\to\infty$,
\begin{equation}\label{eq:outermass}
I_{out}\coloneqq\int_{B_1\setminus B_{e^{-\delta/\varepsilon}}}\lambda_\mu U_\mu^{\frac{N}{N-1}}e^{U_\mu^{\frac{N}{N-1}}}\md x
=K_N\varepsilon^{\frac{N}{N-1}}+o(\varepsilon^{\frac{N}{N-1}}),
\end{equation}
where $K_N=\Lambda_N e^{-H_{N-1}}\Gamma\left(\frac{2N-1}{N-1}\right)>0$.
\end{lemma}

\begin{proof}
Using the change of variable $r=e^{-s}$, we obtain
\begin{align*}
    &\varepsilon^{-\frac{N}{N-1}}\int_{B_1\setminus B_{e^{-\delta/\varepsilon}}}\lambda_\mu U_\mu^{\frac{N}{N-1}}e^{U_\mu^{\frac{N}{N-1}}}\md x\\
    =&\varepsilon^{-\frac{N}{N-1}}\lambda_\mu\sigma_{N-1}\int_{e^{-\delta/\varepsilon}}^1 r^{N-1} U_\mu^{\frac{N}{N-1}}(r)e^{U_\mu^{\frac{N}{N-1}}(r)}\md r\\
    =&\int_0^\infty \frac{\lambda_\mu\sigma_{N-1}}{\varepsilon}\left(\mu^{\frac{1}{N-1}}U_\mu(e^{-s})\right)^{\frac{N}{N-1}}e^{(U_\mu(e^{-s}))^{\frac{N}{N-1}}}e^{-Ns} \mathbf 1_{[0,\delta/\varepsilon]}(s)\md s.
\end{align*}
By Lemma~\ref{lem:AKG}, ${\lambda_\mu}/{\varepsilon}\to N^N e^{-H_{N-1}}$ as $\mu\to\infty$. By Lemma~\ref{lem:physical}, $\mu^{\frac{1}{N-1}}U_\mu(e^{-s})\to Ns$ as $\mu\to\infty$ and $\mu^{\frac{1}{N-1}}U_\mu(e^{-s})\leq D_\mu\log(e^{s})\leq 2Ns $. By the Dominated Convergence Theorem, we obtain:
\begin{align*}
\lim_{\mu\to\infty}\varepsilon^{-\frac{N}{N-1}}\int_{B_1\setminus B_{e^{-\delta/\varepsilon}}}\lambda_\mu U_\mu^{\frac{N}{N-1}}e^{U_\mu^{\frac{N}{N-1}}}\md x
&=\int_0^{\infty}\sigma_{N-1}N^N e^{-H_{N-1}}\cdot(Ns)^{\frac{N}{N-1}}e^{-Ns}\md s\\
&=\Lambda_N e^{-H_{N-1}}\Gamma\left(\frac{2N-1}{N-1}\right).
\end{align*}
\end{proof}

\subsection{The integral on the intermediate annulus}
The preceding estimates determine the integral in the inner ball 
and the outside ball. It remains to estimate the integral
in the intermediate annulus.
 We define~$\Phi_N$ and~$c_\delta$ by
\begin{equation}\label{eq:def of c delta}
\Phi_N(t)=1-t-(1-t)^{\frac{N}{N-1}}\quad(0\leq t\leq1)\,,
\qquad c_\delta=\min_{0\leq t\leq1-N\delta/2}\frac{\Phi_N(t)}{t}\,.
\end{equation}
The quotient takes the value~$\frac{1}{N-1}$ at~$t=0$. By concavity, $(1-t)^{\frac{1}{N-1}}\leq1-t/(N-1)$, and we have~$\Phi_N(t)\geq t(1-t)/(N-1)$. Thus~$c_\delta\geq \frac \delta 2\cdot\frac{N}{N-1}>0$.

\begin{lemma}\label{lem:neck}
Assume~$N\geq3$ and fix~$\delta$ as in~\eqref{eq:delta}. Choose~$A>\max\left\{2, \frac{N}{c_\delta(N-1)^2}\right\}$. Then the radii of the balls in Proposition~\ref{prop:inner} and Lemma~\ref{lem:outermass} satisfy the following relation: $0<a_\mu<e^{-\delta/\varepsilon}<1$ for large~$\mu$, and we have
\begin{equation}\label{eq:neck}
 I_{mid}\coloneqq\int_{B_{e^{-\delta/\varepsilon}}\setminus B_{a_\mu}}\lambda_\mu U_\mu^{\frac{N}{N-1}}e^{U_\mu^{\frac{N}{N-1}}}\md x
\leq \frac{\Lambda_N}{c_\delta}\varepsilon^{A (N-1) c_\delta}=o(\varepsilon^{\frac{N}{N-1}}).
\end{equation}
\end{lemma}
\begin{proof}
By~\eqref{eq:AKG} and~\eqref{eq:scale}, when $\mu\to\infty$, we have
\begin{equation*}
\log(1/r_\mu)=\frac{1}{N\varepsilon}-\frac{H_{N-1}}{N}+o(1)\,.
\end{equation*}
Since~$\log e^{-\delta/\varepsilon}=-\delta/\varepsilon$ and~$\delta<1/(2N)$, we have
\begin{align*}
    \log\frac{a_\mu}{e^{-\delta/\varepsilon}}&=-\frac{1}{N\varepsilon}+\frac{H_{N-1}}{N}+\frac{A(N-1)}{N}\log\frac{1}{\varepsilon}+\frac{\delta}{\varepsilon}+o(1)\to-\infty.
\end{align*}
Hence $a_\mu<e^{-\delta/\varepsilon}$ for large $\mu$. Next, we compute the integral. Following the computation of $I_{in}$ in the proof of Proposition~\ref{prop:inner}, we use the logarithmic coordinates and deduce that:
\begin{align*}
I_{mid}&=\int_{B_{e^{-\delta/\varepsilon}}}\lambda_\mu U_\mu^{\frac{N}{N-1}}e^{U_\mu^{\frac{N}{N-1}}}\md x-\int_{B_{a_\mu}}\lambda_\mu U_\mu^{\frac{N}{N-1}}e^{U_\mu^{\frac{N}{N-1}}}\md x\\
&=N^N\sigma_{N-1}\int_{L_\varepsilon}^{\log\left(1+(\frac{e^{-\frac\delta\varepsilon}}{r_\mu})^{\frac{N}{N-1}}\right)}(1+\varepsilon\eta_\varepsilon(r))^{\frac{N}{N-1}}\exp\left\{\frac{(1+\varepsilon\eta_\varepsilon(r))^{\frac{N}{N-1}}-1}{\varepsilon}\right\} r^{N-1}\frac{\md r}{\md\ell}\md \ell
\end{align*}
Notice that $r^{N-1}(\ell)\cdot\frac{\md r}{\md \ell}=\frac{N-1}{N}x^{N-2}(\ell)e^{(N-1)\ell}$ and $x(\ell)\leq1$. Moreover, since $r(L_\varepsilon)\to+\infty$ as $\varepsilon\to0^+$, by Proposition~\ref{prop:outer}, we have $1+\varepsilon\eta_{\varepsilon}(r)\leq1+\varepsilon\eta_0(r)=1-\varepsilon(N-1)\ell$. Combining these estimates with the monotonicity of the exponential function, we have
\begin{align*}
    I_{mid}\leq \int_{L_\varepsilon}^{\log\left(1+(\frac{e^{-\frac\delta\varepsilon}}{r_\mu})^{\frac{N}{N-1}}\right)} \Lambda_N(N-1)\exp\left\{-\frac{\Phi_N(\varepsilon(N-1)\ell)}{\varepsilon}\right\}\md\ell.
\end{align*}
Now we check $\varepsilon(N-1)\ell\in[0,1-\frac{N\delta}{2}]$. In fact, for sufficiently large $\mu$, we have
\begin{align*}
    \log\left(1+\left(\frac{e^{-\delta/\varepsilon}}{r_\mu}\right)^{\frac{N}{N-1}}\right)&=\frac{N}{N-1}\log\frac{e^{{-\delta}/\varepsilon}}{r_\mu}+o(1)=\frac{1-N\delta}{\varepsilon(N-1)}-\frac{H_{N-1}}{N-1}+o(1),\\
    \varepsilon(N-1)\ell&\leq 1-N\delta-\varepsilon H_{N-1}+o(\varepsilon)\leq 1-\frac{N\delta}{2}.
\end{align*}
Hence, by the definition~\eqref{eq:def of c delta} of $c_\delta$, we have $\Phi_N(\varepsilon(N-1)\ell)\geq c_\delta\varepsilon(N-1)\ell$. Then
\begin{align*}
I_{mid}&\leq\int_{L_\varepsilon}^{\log\left(1+(\frac{e^{-\frac\delta\varepsilon}}{r_\mu})^{\frac{N}{N-1}}\right)} \Lambda_N(N-1)e^{-c_\delta(N-1)\ell}\md\ell\\
&\leq \int_{L_\varepsilon}^{+\infty}\Lambda_N(N-1)e^{-c_\delta(N-1)\ell}\md\ell\\
&=\frac{\Lambda_N}{c_\delta}e^{-c_\delta(N-1)L_\varepsilon}\\
&=\frac{\Lambda_N}{c_\delta}\varepsilon^{Ac_\delta(N-1)}\\
&=o(\varepsilon^{\frac{N}{N-1}}).
\end{align*}
This proves~\eqref{eq:neck}.
\end{proof}

\begin{proof}[Proof of Theorem~\ref{th:expansion}]
By Proposition~\ref{prop:shoot}, there is exactly one pair of solution $(\lambda_\mu,U_\mu)$ at each height~$\mu>0$, which is parametrized continuously. We fix~$\delta$ and~$A$ as in Lemma~\ref{lem:neck}. By~\eqref{eq:energyid}, for large~$\mu$,
\begin{equation*}
\En(U_\mu)
=I_{in}+I_{mid}+I_{out}.
\end{equation*}
By~\eqref{eq:innermass}, the first term is~$\Lambda_N+O_A(\varepsilon^2)$, and~$\varepsilon^2=o(\varepsilon^{\frac{N}{N-1}})$ since~$N\geq3$. By~\eqref{eq:neck}, the second term is~$o(\varepsilon^{\frac{N}{N-1}})$. By~\eqref{eq:outermass}, the third term is~$K_N\varepsilon^{\frac{N}{N-1}}+o(\varepsilon^{\frac{N}{N-1}})$. Their sum gives~\eqref{eq:mainexp}.
\end{proof}
\section{Thresholds and concentration}\label{sec:consequences}
\subsection{Energy thresholds}
By Proposition~\ref{prop:shoot}, $\En(U_\mu)$ and~$\lambda_\mu$ are continuous with respect to the parameter~$\mu$ on the interval $(0,\infty)$. Together with their asymptotics as $\mu\to0^+$ and $\mu\to+\infty$, we know the maxima of both $\En(U_\mu)$ and $\lambda_\mu$ are attained.

\begin{proof}[Proof of Theorem~\ref{th:energy}]
By Proposition~\ref{prop:small}, $\En(U_\mu)\to0$ as~$\mu\to0^+$. By Theorem~\ref{th:expansion}, $\En(U_\mu)\to\Lambda_N$ as~$\mu\to+\infty$, and~$\En(U_\mu)>\Lambda_N$ for large~$\mu$ because~$K_N>0$. Thus the finite maximum~$\Lambda_N^\ddagger=\max_{\mu>0}\En(U_\mu)>\Lambda_N$ and is attained at some~$\mu_{\max}\in(0,+\infty)$.

For each~$0<\Lambda<\Lambda_N^\ddagger$,  the intermediate value theorem give a $\mu_1$ in~$(0,\mu_{\max})$ and a solution $U_{\mu_1}$ such that $\En(U_{\mu_1})=\Lambda$. If also~$\Lambda>\Lambda_N$, then there exists $\mu_2\in(\mu_{\max},+\infty)$, which corresponds to another solution $U_{\mu_2}$, such that $\En(U_{\mu_2})=\Lambda$. When~$\Lambda=\Lambda_N^\ddagger$, then ~$\En(U_{\mu_{\max}})=\Lambda_N^\ddagger$. By Proposition~\ref{prop:shoot} and the variational equivalence in Section~\ref{sec:shooting}, we complete the proof of Theorem~\ref{th:energy}.
\end{proof}

\begin{proof}[Proof of Corollary~\ref{cor:lambda}]
By Proposition~\ref{prop:small}, $\lambda_\mu\to0$ as~$\mu\to0^+$, and~\eqref{eq:AKG} deduces that~$\lambda_\mu=O(\mu^{-\frac{N}{N-1}})$ as~$\mu\to\infty$. Since~$\lambda_\mu>0$, the finite maximum~$\lambda_N^\ddagger=\max_{\mu>0}\lambda_\mu$ is positive and attained by some $\bar{\mu}_{max}\in(0,\infty)$. For each~$0<\lambda<\lambda_N^\ddagger$, there are two distinct $\mu_1\in(0,\bar{\mu}_{max})$ and $\mu_2\in(\bar{\mu}_{max},+\infty)$ such that $\lambda_{\mu_1}=\lambda=\lambda_{\mu_2}$. By Proposition~\ref{prop:shoot}, every positive weak solution is determined by its height $\mu$. This concludes the proof of Corollary~\ref{cor:lambda}. 
\end{proof}
Furthermore, we can extend the results of Theorem~\ref{th:energy} and Corollary~\ref{cor:lambda} to arbitrary balls.
\begin{corollary}\label{cor:balls}
Let~$N\geq3$, $R>0$ and~$x_0\in\RR^N$, and set~$\Omega=B_R(x_0)$. On~$W_0^{1,N}(\Omega)$, write~$\En_\Omega,\F_\Omega$ for the functionals~$\En,\F$ with~$\B$ replaced by~$\Omega$. Theorem~\ref{th:energy} holds for~$\F_\Omega$ at prescribed~$\En_\Omega$ with the same threshold~$\Lambda_N^\ddagger$. For~\eqref{eq:PDE} on~$\Omega$ with zero Dirichlet data, Corollary~\ref{cor:lambda} holds with threshold~$R^{-N}\lambda_N^\ddagger$.
\end{corollary}

\begin{proof}
By changing variables, we have
\begin{equation*}
\En_\Omega(U(\cdot))=\En(U(x_0+R(\cdot)))\,,\qquad \F_\Omega(U(\cdot))=R^N\F(U(x_0+R(\cdot))).
\end{equation*}
Thus, the Dirichlet energy is invariant, and the positive critical points are in bijective correspondence because the functionals $\F$ and $\F_\Omega$ differ by the positive factor~$R^N$ under this transformation. That is, Theorem~\ref{th:energy} holds for~$\F_\Omega$ at prescribed~$\En_\Omega$ with the same threshold~$\Lambda_N^\ddagger$. 

For the equation \eqref{eq:PDE} on~$\Omega$ with multiplier~$\lambda$, use the test function~$x\mapsto\varphi((x-x_0)/R)$ for~$\varphi\in W_0^{1,N}(\B)$. By changing variables in the weak formulation, we obtain:
\begin{equation*}
\int_{\B}|\nabla U|^{N-2}\nabla U\cdot\nabla\varphi\md y
=R^N\lambda\int_{\B} U^{\frac{1}{N-1}} e^{U^\frac{N}{N-1}}\varphi\md y\,.
\end{equation*}
The inverse change of variables gives the converse, so the multiplier $\lambda$ for $\Omega$ corresponds to~$R^{N}\lambda$ for~the unit ball. Therefore, Corollary~\ref{cor:lambda} holds with threshold~$R^{-N}\lambda_N^\ddagger$.
\end{proof}

\subsection{Concentration and exponential mass}
\begin{proof}[Proof of Theorem~\ref{th:compact}]
Set~$\mu_j=u_j(0)$, so~$(\lambda_j,u_j)=(\lambda_{\mu_j},U_{\mu_j})$ by Proposition~\ref{prop:shoot}. Passing to a subsequence, we have~$\mu_j\to\mu_*\in[0,\infty]$. For~$0<\mu_*<\infty$, by continuity, $(\lambda_{\mu_j},U_{\mu_j})$ converges to~$(\lambda_{\mu_*},U_{\mu_*})$ in~$\RR\times C^1(\overline{\B})$. For~$\mu_*=0$, $\lambda_j\to0$ and ~$\{U_{\mu_j}/\mu_j\}$ is bounded in~$C^1(\overline{\B})$ by Proposition~\ref{prop:small}, so~$u_j\to0$ in $C^1$-norm.

Therefore, it remains to consider the case~$\mu_*=\infty$. By equations~\eqref{eq:AKG} and~\eqref{eq:mainexp}, we have $\lambda_j\to0$ and~$\En(u_j)\to\Lambda_N$. By \eqref{eq:physical}, $u_j\to0$ in~$C^1(\overline{\B}\setminus B_a)$ for each~$a\in(0,1)$. Since~$W_0^{1,N}(\B)$ is reflexive, we obtain a weakly convergent subsequence. The compact embedding~$W_0^{1,N}(\B)\hookrightarrow L^N(\B)$ and the $C^1$-convergence of $u_j$ on the annuli force the weak limit to vanish almost everywhere. Hence~$u_j\rightharpoonup0$ in~$W_0^{1,N}(\B)$.

For any~$a\in(0,1)$, as $j\to+\infty$, we have
\[\int_{\B\setminus B_a(0)}|\nabla u_j|^N\md x\leq |\B|\cdot\|u_j\|^N_{C^1[a,1]}\to0.
\]
Together with $\En(u_j)\to \Lambda_N$, we have $|\nabla u_j|^N\md x\rightharpoonup \Lambda_N\delta_0$.
To deal with $\lambda_j u_j^{\frac{N}{N-1}}e^{u_j^{\frac{N}{N-1}}}\md x$, we set~$\varepsilon_j=\mu_j^{-\frac{N}{N-1}}$. By Lemma~\ref{lem:fixed}, 
 for fixed~$R>0$, $Rr_{\mu_j}<a<1$ for large~$j$. It follows that
\begin{align*}
    \int_{\B\setminus B_a(0)}\lambda_j u_j^{\frac{N}{N-1}}e^{u_j^{\frac{N}{N-1}}}\md x&\leq  \int_{\B\setminus B_{R r_{\mu_j}}(0)}\lambda_j u_j^{\frac{N}{N-1}}e^{u_j^{\frac{N}{N-1}}}\md x\\
    &=\En(u_j)-  \int_{B_{R r_{\mu_j}}(0)}\lambda_j u_j^{\frac{N}{N-1}}e^{u_j^{\frac{N}{N-1}}}\md x
\end{align*}
Following the computation of $I_{in}$ in Proposition~\ref{prop:inner}, we have
\begin{align*}
    &\int_{B_{R r_{\mu_j}}(0)}\lambda_j u_j^{\frac{N}{N-1}}e^{u_j^{\frac{N}{N-1}}}\md x\\
    =&N^N\SN\int_0^{R}r^{N-1}(1+\varepsilon_j\eta_{\varepsilon_j}(r))^{\frac{N}{N-1}}\exp\left\{\frac{(1+\varepsilon_j\eta_{\varepsilon_j}(r))^{\frac{N}{N-1}}-1}{\varepsilon_j}\right\}\md r\\
    =&N^N\int_{B_R(0)}(1+\varepsilon_j\eta_{\varepsilon_j})f_{\varepsilon_j}(\eta_{\varepsilon_j})\md x.
\end{align*}
 Recall that $f_{\varepsilon_j}$ is defined by \eqref{eq:etaequation}. 
 By Lemma~\ref{lem:fixed}, $\eta_{\varepsilon_j}\to \eta_0$ in $C^1[0,R]$. Hence,
 \begin{align*}
    \limsup_{j\to\infty} \int_{\B\setminus B_a(0)}\lambda_j u_j^{\frac{N}{N-1}}e^{u_j^{\frac{N}{N-1}}}\md x&\leq \Lambda_N-N^N\int_{B_R(0)}e^{\frac{N}{N-1}\eta_0}\md x\to0\quad\text{as }R\to+\infty.
 \end{align*}
 Therefore, we have $\lambda_j u_j^{\frac{N}{N-1}} e^{u_j^{\frac{N}{N-1}}}\md x\rightharpoonup\Lambda_N\delta_0\,$.
\end{proof}


Theorem~\ref{th:compact} describes the concentration of the Dirichlet
energy and the source measure. We now consider the mass $\F(U_\mu)$. To determine its total value, we use a radial
Pohozaev identity that relates the exponential integral to the
multiplier $\lambda$.
\begin{proposition}\label{prop:poho}
Let~$N\geq3$ and let~$(\lambda,U)\in(0,\infty)\times W_0^{1,N}(\B)$ be a positive weak solution of~\eqref{eq:PDE} on~$\B$. Then
\begin{equation}\label{eq:poho}
\lambda\F(U)=\lambda\int_{\B}\left({e^{U^{\frac{N}{N-1}}}-1}\right)\md x
=\frac{\SN}{N}\left(-U'(1)\right)^N.
\end{equation}
\end{proposition}

\begin{proof}
By \eqref{eq:radialflux}, we have
\begin{align*}
    \frac{\md }{\md r}\left(r^N(-U'(r))^N\right)&=\frac{\md }{\md r}\left[(r^{N-1}(-U'(r))^{N-1})^{\frac{N}{N-1}}\right]\\
    &=\frac{N}{N-1}(-rU'(r))\cdot\lambda r^{N-1}U^{\frac{1}{N-1}}(r)e^{U^{\frac{N}{N-1}}(r)}\\
    &=-{\lambda }r^N\cdot\frac{\md}{\md r}\left[{e^{U^{\frac{N}{N-1}}(r)}-1}\right]
\end{align*}
Fix $a\in(0,1)$, by integration, we obtain that
\begin{align*}
    (-U'(1))^N-a^N(-U'(a))^N&=-{\lambda }\left[r^N\left.{e^{U^{\frac{N}{N-1}}(r)}}\right|^1_a-\int_a^1Nr^{N-1}e^{U^{\frac{N}{N-1}}(r)}\md r\right]
\end{align*}
Next, let $a\to0^+$, we have
\begin{equation*}
\frac{\SN}{N}(-U'(1))^N
=\lambda\int_{\B}\left({e^{U^{\frac{N}{N-1}}}-1}\right)\md x.
\end{equation*}
\end{proof}
Combining the Pohozaev identity with the large-height asymptotics
of the multiplier $\lambda$, we can deduce the limit of $\F(U_\mu)$. The uniform convergence of $U_\mu$ to zero
on fixed annuli then shows that this mass concentrates at the origin.
\begin{corollary}\label{cor:expmass}
Let~$N\geq3$ and let $U_\mu$ be given by~\eqref{eq:shoot}. As~$\mu\to\infty$, we have
\begin{align*}
\F(U_\mu)&\to |\B|e^{H_{N-1}},\\
 \left(e^{U_\mu^{\frac{N}{N-1}}}-1\right)\md x&\rightharpoonup |\B|e^{H_{N-1}}\delta_0
\quad\text{as Radon measures on }\overline{\B}\,.
\end{align*}
\end{corollary}

\begin{proof}
Define~$\varepsilon=\mu^{-{\frac{N}{N-1}}}$ and~$D_\mu$ as in Lemma~\ref{lem:AKG}, then~$[-U_\mu'(1)]^N=\varepsilon D_\mu^N$. Thus~\eqref{eq:poho} and~\eqref{eq:AKG} yield
\begin{equation*}
\F(U_\mu)=\frac{\SN}{N}\frac{D_\mu^N}{\lambda_\mu/\varepsilon}
\longrightarrow\frac{\SN}{N}\frac{N^N}{ N^N e^{-H_{N-1}}}=|\B|e^{H_{N-1}}\,.
\end{equation*}
For each~$a\in(0,1)$, \eqref{eq:physical} gives~$U_\mu=\mu^{-{\frac{1}{N-1}}}\cdot \mu^{\frac{1}{N-1}}U_\mu\to0$ uniformly on~$\overline{\B}\setminus B_a$ as $\mu\to+\infty$. Hence, for any \(\varphi\in C(\overline{\B})\), we have
\[
\begin{aligned}
&\left|\int_{\overline{\B}}\varphi\left(e^{U_\mu^{\frac{N}{N-1}}}-1\right)\md x
      -\F(U_\mu)\varphi(0)\right|
\\
\le&
\int_{B_a(0)}|\varphi(x)-\varphi(0)|\left(e^{U_\mu^{\frac{N}{N-1}}}-1\right)\md x+\int_{\overline{\B}\setminus B_a(0)}
|\varphi(x)-\varphi(0)|\left(e^{U_\mu^{\frac{N}{N-1}}}-1\right)\md x\\
\le&\,\,
\F(U_\mu)\sup_{x\in B_a(0)}|\varphi(x)-\varphi(0)|
+2\|\varphi\|_\infty\,\int_{\overline{\B}\setminus B_a(0)}\left(e^{U_\mu^{\frac{N}{N-1}}}-1\right)\md x\\
\to&\,\,0\qquad\text{as }a\to0^+.
\end{aligned}
\]
Thus
\[
\int_{\overline{\B}}\varphi\left(e^{U_\mu^{\frac{N}{N-1}}}-1\right)\md x \to|\B|e^{H_{N-1}}\varphi(0).
\]
\end{proof}

\section{Energy for perturbed equations}\label{ext:section}
In this section, we prove Theorems~\ref{ext:pert} and~\ref{ext:power}. For $\theta\in\{1/(N-1),N-1\}$, testing~\eqref{ext:pde} with $u$ shows $\lambda>0$. By~\eqref{eq:localexp}, we have $\lambda A(u)u^\theta e^{u^{\frac{N}{N-1}}}\in L^2(\B)$. Lemma~\ref{lem:signedbound} then gives an $L^{\infty}$ bound for $u$ and yields $C^{1,\alpha}$ regularity up to the boundary. Moreover, we can apply Serra's symmetry theorem~\cite[Theorem~1(a)]{Serra} as in Lemma~\ref{lem:reg}. The  radial solution $u$ thus satisfies
\[
 r^{(N-1)}(-u'(r))^{(N-1)}=\lambda\int_0^r s^{(N-1)} A(u(s))u(s)^\theta e^{u(s)^{\frac{N}{N-1}}}\md s>0
 \quad (0<r\leq1).
\]
If, in addition, $A$ is locally Lipschitz on $(0,\infty)$, by repeating the proof of Proposition~\ref{prop:shoot}, then every height $\mu>0$ determines a unique solution pair $(\lambda,u)$ with $u(0)=\mu$, which depends continuously on $\mu$ in $\RR\times C^1(\overline{\B})$.

\subsection{Estimates for the rescaled radial profile}

Fix a positive solution $(\lambda,u)$ and write $\mu=u(0)$ and $\varepsilon=\mu^{-{\frac{N}{N-1}}}$. Define the scale $\bar{r}_\mu$ and the rescaled radius $r$ by
\[
 \bar{r}_\mu^N\lambda A(\mu)\mu^{\theta+1}e^{\mu^\frac{N}{N-1}}=N^N,
 \qquad \bar{R}_\varepsilon=\frac 1{\bar{r}_\mu}.
\]
Use the same rescaled profile as for the unperturbed equation:
\[
 \eta_\varepsilon(r)=\mu^{\frac{1}{N-1}}\bigl(u(\bar{r}_\mu r)-\mu\bigr),\qquad
 P_\varepsilon(r)=r^{N-1}(-\eta_\varepsilon'(r))^{N-1},\qquad
 Q_\varepsilon(r)=\frac{P_\varepsilon(r)}{N^{N-1}}.
\]
Then $\eta_\varepsilon$ satisfies $-\Delta_N\eta_\varepsilon=N^N F_\mu(\eta_\varepsilon)$ on $B_{\bar{R}_\varepsilon}(0)$,
where
\begin{equation}\label{ext:source}
 F_\mu(y)=\frac{A(\mu+\mu^{-\frac{1}{N-1}}y)}{A(\mu)}(1+\varepsilon y)^\theta
 \exp\!\left(\frac{(1+\varepsilon y)^{\frac{N}{N-1}}-1}{\varepsilon}\right),
 \qquad -\varepsilon^{-1}<y\leq0.
\end{equation}
 As before, in the logarithmic coordinates, we set $\ell=\log(1+r^{\frac{N}{N-1}})$, $x(\ell)=1-e^{-\ell}$, and $k(\ell)=(N-1)x^{N-2}e^{-\ell}$.
Since $\frac{\md\ell}{\md r}=\frac{Nx}{(N-1)r}$, for $0<\ell<\log(1+\bar{R}_\varepsilon^{\frac{N}{N-1}})$, we have
\begin{equation}\label{ext:system}
 \begin{aligned}
 \frac{\md}{\md \ell}\eta_\varepsilon(r(\ell))&=-\frac{N-1}{x(\ell)}Q_\varepsilon^{\frac{1}{N-1}}(r(\ell)),\quad
 \frac{\md}{\md \ell} Q_\varepsilon(r(\ell))=\frac{(N-1)r^N(\ell)}{x(\ell)} F_\mu(\eta_\varepsilon(r(\ell)))
 ,\\
 (\eta_\varepsilon,Q_\varepsilon)(0)&=(0,0),\quad
 \eta_\varepsilon(\bar{R}_\varepsilon)=-\varepsilon^{-1},
 \end{aligned}
\end{equation}
 The equation of $Q_\varepsilon$ holds almost everywhere, with $Q_\varepsilon$ absolutely continuous. Testing~\eqref{ext:pde} with $u$, we obtain that
\begin{align}
 \En(u)
 &=\lambda\sigma_{N-1}\int_0^{\bar{R}_\varepsilon} (\bar{r}_\mu r)^{N-1} A(u(\bar{r}_\mu r))u^{\theta+1}(\bar{r}_\mu r)e^{u^{\frac{N}{N-1}}(\bar{r}_\mu r)}\bar{r}_\mu \md r\nonumber\\
 &=\SN N^N\int_0^{\bar{R}_\varepsilon}r^{N-1}(1+\varepsilon\eta_\varepsilon(r))F_\mu(\eta_\varepsilon(r))\md r\nonumber\\
 &=\Lambda_N\int_0^{\log(1+\bar{R}_\varepsilon^{\frac{N}{N-1}})}(1+\varepsilon\eta_\varepsilon(r(\ell)))\cdot\frac{\md}{\md\ell}Q_\varepsilon(r(\ell))\md \ell.\label{ext:energy}
\end{align}
For the limiting case, we define
\begin{align*}
 \eta_0(r)&=-(N-1)\log(1+r^{\frac{N}{N-1}})=-(N-1)\ell,\\ P_0(r)&\coloneqq r^{N-1}(-\eta_0'(r))^{N-1},\qquad Q_0(r)\coloneqq\frac{P_0(r)}{N^{N-1}}   =x^{N-1}(\ell) ,
\end{align*}
In particular, we have
\(
 \frac{\md}{\md \ell} Q_0(r(\ell))=k(\ell)
\).
Changing variables from $\ell$ to $x$ gives
\begin{equation}\label{ext:moments}
\begin{aligned}
 \int_0^\infty k(\ell)\md\ell&=1,\\
 \int_0^\infty\eta_0(r(\ell)) k(\ell)\md\ell
 &=(N-1)^2\int_0^1 x^{N-2}\log(1-x)\md x=-(N-1)H_{N-1} .
 \end{aligned}
\end{equation}

Now we choose $K>0$ with $\frac{K}{2(N-1)}>\theta+\frac{N}{N-1}+4$, and set $L_\varepsilon=\log(1+\varepsilon^{-\frac{K}{N-1}})$. In what follows, $\mu$ is sufficiently large. We write $B(\theta,y)=\theta y+\frac{Ny^2}{2(N-1)^2}\,$.

\begin{lemma}\label{ext:central}
For each fixed $M>0$ and $-M(1+L_\varepsilon)\leq y\leq0$, we have
\begin{equation}
 e^{-\frac{N}{N-1}y}F_\mu(y)=1+\varepsilon B(\theta,y)+d\varepsilon^{\frac{N}{N-1}} y+R_\mu(y),
\end{equation}
where
\begin{equation}\label{ext:taylor}
 |R_\mu(y)|\leq C_M\varepsilon^2(1+|y|^4)
   +o(1)\varepsilon^{\frac{N}{N-1}}(1+|y|).
\end{equation}
The $o(1)$ is uniform in $y$, and the second term in the bound may be omitted for $A\equiv1$. Moreover, $L_\varepsilon<\log(1+\bar{R}_\varepsilon^{\frac{N}{N-1}})$, and for $0\leq\ell\leq L_\varepsilon$,
\begin{equation}\label{ext:compare}
 |Q_\varepsilon(r(\ell))-Q_0(r(\ell))|\leq C\varepsilon,\qquad
 |\eta_\varepsilon(r(\ell))-\eta_0(r(\ell))|\leq C\varepsilon(1+\ell).
\end{equation}
\end{lemma}

\begin{proof}
First, we expand~\eqref{ext:source}. Traverse $[y,0]$ from $0$ to $y$ using steps $\Delta y=-1$, except possibly for the final step, for which $-1<\Delta y<0$. Denote $\tilde y$ by the start of the current step and set
\[
 t=\mu+\mu^{-\frac{1}{N-1}}\tilde y,\quad
 \Delta t=\mu^{-\frac{1}{N-1}}\Delta y=t^{-\frac{1}{N-1}}(t/\mu)^{\frac{1}{N-1}}\Delta y,\quad
 (t/\mu)^{\frac{1}{N-1}}\Delta y\in[-1,0].
\]
Then $t/\mu=1+O(\varepsilon(1+L_\varepsilon))$ and $t\leq\mu$. By condition~\eqref{ext:inc},
\[
\begin{aligned}
 A(t+\Delta t)-A(t)
 =\mu^{-\frac{N^2}{(N-1)^2}}\bigl[d(t/\mu)^{\frac{1}{N-1}-\frac{N^2}{(N-1)^2}}\Delta y+o(1)\bigr],
\end{aligned}
\]
uniformly over the steps. Since $A(\mu)\to1$, summing the increments gives
\begin{equation}\label{eq:Aexpansion}
 \frac{A(\mu+\mu^{-\frac{1}{N-1}}y)}{A(\mu)}
 =1+d\varepsilon^\frac{N}{N-1} y+o(1)\varepsilon^\frac{N}{N-1}(1+|y|).
\end{equation}
By Taylor expansion, we have
\[
 \theta\log(1+\varepsilon y)+\frac{(1+\varepsilon y)^\frac{N}{N-1}-1}{\varepsilon}
 =\frac{N}{N-1}y+\varepsilon B(\theta,y)+O\bigl(\varepsilon^2(|y|^2+|y|^3)\bigr).
\]
Since $\varepsilon(1+L_\varepsilon)^2\to0$, together with~\eqref{eq:Aexpansion}, we deduce~\eqref{ext:taylor}.

Next, we compare the profiles for $0\leq\ell\leq\log 2$. On this interval, while the solution exists, we have $0\leq 1+\varepsilon\eta_\varepsilon\leq1$ and  $F_\mu(\eta_\varepsilon)\leq C$. Then $Q_\varepsilon(r(\ell))\leq C r^N(\ell)$ by~\eqref{ext:system}.
 Since $r^\frac{N}{N-1}(\ell)/x(\ell)=e^\ell$, integration of the first equation in~\eqref{ext:system} gives $|\eta_\varepsilon(r(\ell))|\leq C(e^\ell-1)$. This excludes $\log(1+\bar{R}^{\frac{N}{N-1}}_\varepsilon)\leq\log 2$. The boundedness of $\eta_\varepsilon$ also gives a uniform positive lower bound for $F_\mu(\eta_\varepsilon)$ on $[0,\log 2]$. Since $Q_\varepsilon(r(\ell))$ and $Q_0(r(\ell))$ are bounded below by $r^N(\ell)$, by \eqref{ext:taylor}, it follows that
\begin{align*}
    |Q_\varepsilon(r(\ell))-Q_0(r(\ell))|&\leq \int_0^\ell \frac{N-1}{x(s)}r^N(s)\left|F_\mu(\eta_\varepsilon(r(s)))-e^{\frac{N}{N-1}\eta_0(r(s))}\right|\md s\\
    &\leq r^N(\ell)\left(\sup_{0\leq s\leq\ell}|\eta_\varepsilon(r(s))-\eta_0(r(s))|+\varepsilon\right),\\
     \left|Q^{\frac{1}{N-1}}_\varepsilon(r(\ell))-Q_0^\frac{1}{N-1}(r(\ell))\right|&\leq C \left(r^N{(\ell)}\right)^{\frac{1}{N-1}-1} |Q_\varepsilon(r(\ell))-Q_0(r(\ell))|\\
     &\leq  C r^{\frac{N}{N-1}}(\ell)\left(\sup_{0\leq s\leq\ell}|\eta_\varepsilon(r(s))-\eta_0(r(s))|+\varepsilon\right).
\end{align*}
Substituting into equation \eqref{ext:system} and integrating, we have:
\[
 \sup_{0\leq s\leq\ell}|\eta_\varepsilon(r(s))-\eta_0(r(s))|\leq C\int_0^\ell e^s\left(\varepsilon+\sup_{0\leq q\leq s}|\eta_\varepsilon(r(q))-\eta_0(r(q))|\right)\md s\quad (0\leq\ell\leq\log 2).
\]
By Gronwall's inequality, we obtain that~\eqref{ext:compare} holds on this fixed interval.

We now extend the estimates to $[\log 2,L_\varepsilon]$. Let $[\log 2, T]\subset[\log 2,L_\varepsilon]$ be the maximal interval such that $|\eta_\varepsilon-\eta_0|\leq1$ and $1+\varepsilon\eta_\varepsilon>0$. It follows that $|\eta_\varepsilon|\leq C(1+\ell)$, $Q_\varepsilon(r(\ell))\geq Q_\varepsilon(r(\log 2))\geq c_1>0$, and $x(\ell)\geq1/2$. By~\eqref{ext:system} and~\eqref{ext:taylor}, we have
\begin{align*}
\left|\frac{\md}{\md\ell} \left[Q_\varepsilon(r(\ell))- Q_0(r(\ell))\right]\right|
&=k(\ell)\left[
e^{\frac{N}{N-1}(\eta_\varepsilon-\eta_0)}
\bigl(1+\varepsilon B(\theta,\eta_\varepsilon)
+d\varepsilon^{\frac{N}{N-1}}\eta_\varepsilon+R_\mu(\eta_\varepsilon)\bigr)-1
\right]\\
&\leq Ce^{-\ell}\bigl[|\eta_{\varepsilon}(r(\ell))-\eta_0(r(\ell))|+\varepsilon(1+\ell)^4\bigr],\\
\left|\frac{\md}{\md\ell}\left[\eta_\varepsilon(r(\ell))-\eta_0(r(\ell))\right]\right|&\leq C\left|Q_\varepsilon(r(\ell))- Q_0(r(\ell))\right|
\end{align*}
By integration, we have
\begin{align*}
|Q_\varepsilon(r(\ell))-Q_0(r(\ell))|&\le C\varepsilon+C\int_{\ell_0}^{\ell}e^{-s}|\eta_{\varepsilon}(r(s))-\eta_0(r(s))|\md s,
\\
|\eta_{\varepsilon}(r(\ell))-\eta_0(r(\ell))|&\le C\varepsilon+C\int_{\ell_0}^{\ell}|Q_\varepsilon(r(s))-Q_0(r(s))|\md s.
\end{align*}
By Lemma~\ref{lem:twoVolterra}, we have 
\begin{equation*}
    |Q_\varepsilon(r(\ell))-Q_0(r(\ell))|\leq C\varepsilon,\quad|\eta_{\varepsilon}(r(\ell))-\eta_0(r(\ell))|\leq C\varepsilon(1+\ell).
\end{equation*}
By continuity, we have $[\log 2,T]=[\log 2, L_\varepsilon]$. On this interval, we have \[1+\varepsilon\eta_\varepsilon(r(\ell))\geq1+\varepsilon\eta_0(r(\ell))-\varepsilon|\eta_\varepsilon(r(\ell))-\eta_0(r(\ell))|\geq1/2.\] Thus $L_\varepsilon<\log(1+\bar{R}_\varepsilon^{\frac{N}{N-1}})$.
\end{proof}

\subsection{Integral on the inner ball}

Define $p_\theta=(N-1)H_{N-1}+\frac{(N-1)^2}{N}\left(\frac{1}{N-1}-\theta\right)$ and set
\[
 M_{\rm in}:=\int_0^{L_\varepsilon}(1+\varepsilon\eta_\varepsilon(r(\ell)))\frac{\md}{\md\ell} Q_\varepsilon(r(\ell)) \md\ell.
\]

\begin{lemma}\label{ext:inner}
At $\ell=L_\varepsilon$, we have
\begin{align}
 Q_\varepsilon(r(L_\varepsilon))
 &=1+p_\theta\varepsilon-\frac{(N-1)^2}{N}d\varepsilon^\frac{N}{N-1}+o(\varepsilon^\frac{N}{N-1}),
       \label{ext:flux}\\
 M_{\rm in}
 &=1+(p_\theta-(N-1)H_{N-1})\varepsilon-\frac{(N-1)^2}{N}d\varepsilon^\frac{N}{N-1}+o(\varepsilon^\frac{N}{N-1}).
       \label{ext:innerexp}
\end{align}
For $A\equiv1$ both remainders are $O(\varepsilon^2)$.
\end{lemma}

\begin{proof}
We define the following $F_*(y)=e^{\frac{N}{N-1}y}(1+\varepsilon B(\theta,y)+d\varepsilon^\frac{N}{N-1} y)$ to approximate $F_\mu(y)$, and define $G_*(y)$ as the following expression:
\[
 \frac{(N-1)e^{\frac{N}{N-1}y}}N\left[
  1+\varepsilon\left(B(\theta,y)-\frac{B_y(\theta,y)}{N/(N-1)}+\frac{B_{yy}(\theta,y)}{N^2/(N-1)^2}\right)
   +d\varepsilon^\frac{N}{N-1}\left(y-\frac{N-1}{N}\right)\right].
\]
We have $G_*'(y)=F_*(y)$. By~\eqref{ext:compare} and $Q_0(r(L_\varepsilon))=(1-e^{-L_\varepsilon})^{N-1}=1+O(e^{-L_\varepsilon})$, we have $Q_\varepsilon(r(L_\varepsilon))=1+O(\varepsilon)$. By Taylor's expansion, there holds:
\begin{equation}\label{ext:taylor expansion of Q}
\left.\left(Q_\varepsilon^{\frac{N}{N-1}}-Q_\varepsilon\right)\right|_{\ell=L_\varepsilon}=\frac{1}{N-1}(Q_\varepsilon(r(L_\varepsilon))-1)+O(\varepsilon^2).
\end{equation}
Next, we apply integration by parts and obtain another expression. We will use the relations: \begin{align*}\frac{\md}{\md \ell}Q_\varepsilon(r(\ell))&=\frac{(N-1)r^N}{x}F_\mu(\eta_\varepsilon)=\left(\frac{\md (r^N)}{\md\ell}\right)F_\mu(\eta_\varepsilon),\\
\left(\frac{NQ^{\frac{1}{N-1}}_\varepsilon(r)}{N-1}-1\right)\frac{\md (r^N)}{\md\ell}F_*(\eta_\varepsilon)&=\frac{\md(r^N)}{\md \ell}\left(\frac{NG_*(\eta_\varepsilon)}{N-1}-F_*(\eta_\varepsilon)\right)-\frac{N}{N-1}\frac{\md\left(r^NG_*(\eta_\varepsilon)\right)}{\md\ell}.
\end{align*}
 Using $r(0)=Q_\varepsilon(0)=0$, we have
\begin{align}
 \left.\left(Q_\varepsilon^{\frac{N}{N-1}}-Q_\varepsilon\right)\right|_{\ell=L_\varepsilon}&=\int_0^{L_\varepsilon}\left(\frac{NQ_\varepsilon^{\frac{1}{N-1}}(r)}{N-1}-1\right)\frac{\md(r^N)}{\md\ell}F_\mu(\eta_\varepsilon)\md\ell\\
 &=\int_0^{L_\varepsilon} \frac{\md (r^N)}{\md\ell}{e^{\frac{N\eta_\varepsilon}{N-1}}}\left[
       \varepsilon\left(-\frac{B_y(\theta,\eta_\varepsilon)}{N/(N-1)}+\frac{B_{yy}(\theta,\eta_\varepsilon)}{N^2/(N-1)^2}\right)\right]\md\ell
       \notag\\
 &\quad-\int_0^{L_\varepsilon} \frac{\md (r^N)}{\md\ell}{e^{\frac{N\eta_\varepsilon}{N-1}}}\left[
       \frac{\varepsilon^{\frac{N}{N-1}}d}{N/(N-1)}\right]\md\ell-\left.\frac{N}{N-1}r^NG_*(\eta_\varepsilon)\right|_{\ell=L_\varepsilon}
       \notag\\
 &\quad+\int_0^{L_\varepsilon}\left(\frac{NQ_\varepsilon^{\frac{1}{N-1}}(r)}{N-1}-1\right)\frac{\md(r^N)}{\md\ell}(F_\mu(\eta_\varepsilon)-F_*(\eta_\varepsilon))\md\ell .
 \label{ext:primitive}
\end{align}
We estimate the terms above. By~\eqref{ext:compare}, $|\eta_\varepsilon(r(\ell))|\leq(N-1)\ell+C\varepsilon(1+\ell)$ for $\ell\in[0,L_\varepsilon]$.
By~\eqref{ext:taylor}, $F_\mu(\eta_\varepsilon)-F_*(\eta_\varepsilon)=e^{\frac{N\eta_\varepsilon}{N-1}}R_\mu(\eta_\varepsilon)$, together with $\frac{\md r^N}{\md\ell}e^{\frac{N\eta_0}{N-1}}=k(\ell)\leq(N-1)e^{-\ell}$, we obtain that
the last integral in~\eqref{ext:primitive} is $O(\varepsilon^2)+o(\varepsilon^{\frac{N}{N-1}})$, with only the $O(\varepsilon^2)$ term for $A\equiv1$.
By~\eqref{ext:compare}, $\eta_\varepsilon(r(L_\varepsilon))=-(N-1)L_\varepsilon+O(\varepsilon(1+L_\varepsilon))$. Thus 
\[
\left.\frac{N}{N-1}r^NG_*(\eta_\varepsilon)\right|_{\ell=L_\varepsilon}=O(e^{(N-1)L_\varepsilon})\cdot O(e^{-NL_\varepsilon})=O(e^{-L_\varepsilon}).
\]
Notice that
\begin{align*}
-\frac{B_y(\theta,y)}{N/(N-1)}+\frac{B_{yy}(\theta,y)}{N^2/(N-1)^2}
&=\frac{1/(N-1)-\theta}{N/(N-1)}-\frac{y}{N-1},\\
\left|\frac{\md (r^N)}{\md\ell}e^{\frac{N\eta_\varepsilon}{N-1}}-k(\ell)\right|&=k(\ell)\left|e^{\frac{N}{N-1}(\eta_\varepsilon-\eta_0)}-1\right|\leq k(\ell)\cdot C\varepsilon(1+\ell).
\end{align*}
Using~\eqref{ext:moments}, we have
\begin{align*}
    &\int_0^{L_\varepsilon} \frac{\md (r^N)}{\md\ell}{e^{\frac{N\eta_\varepsilon}{N-1}}}\left[
       \varepsilon\left(-\frac{B_y(\theta,\eta_\varepsilon)}{N/(N-1)}+\frac{B_{yy}(\theta,\eta_\varepsilon)}{N^2/(N-1)^2}\right)-\left[
       \frac{\varepsilon^{\frac{N}{N-1}}d}{N/(N-1)}\right]\right]\md\ell\\
       =&\int_0^{+\infty}k(\ell)\left[
       \varepsilon\left(-\frac{B_y(\theta,\eta_0)}{N/(N-1)}+\frac{B_{yy}(\theta,\eta_0)}{N^2/(N-1)^2}\right)\right]\md\ell+O(\varepsilon^2)\\
       &\qquad\qquad\qquad-\left[
       \frac{\varepsilon^{\frac{N}{N-1}}d}{N/(N-1)}\right]+O(\varepsilon^{\frac{N}{N-1}+1})\\
       =&\varepsilon\left(\frac{1/(N-1)-\theta}{N/(N-1)}+H_{N-1}\right)-\left[
       \frac{\varepsilon^{\frac{N}{N-1}}d}{N/(N-1)}\right]+O(\varepsilon^2)+o(\varepsilon^{\frac{N}{N-1}}).
\end{align*}
For $A\equiv1$, the error term above is $O(\varepsilon^2)$.
Comparing \eqref{ext:taylor expansion of Q} with~\eqref{ext:primitive}, we have
\begin{align*}
 Q_\varepsilon(r(L_\varepsilon))
 &=1+p_\theta\varepsilon-\frac{(N-1)^2}{N}d\varepsilon^\frac{N}{N-1}+O(\varepsilon^2)+o(\varepsilon^\frac{N}{N-1}),\\
 M_{\rm in}&=Q_\varepsilon(r(L_\varepsilon))+\varepsilon\int_0^{L_\varepsilon}\eta_\varepsilon\frac{\md (r^N)}{\md\ell}F_\mu(\eta_\varepsilon)\md\ell\\
 &=Q_\varepsilon(r(L_\varepsilon))+\varepsilon\int_0^{L_\varepsilon}\eta_\varepsilon\frac{\md (r^N)}{\md\ell}e^{\frac{N\eta_\varepsilon}{N-1}}\md\ell+O(\varepsilon^2)\\
 &=Q_\varepsilon(r(L_\varepsilon))+\varepsilon\int_0^{+\infty}\eta_0k(\ell)\md\ell+O(\varepsilon^2)\\
 &=1+(p_\theta-(N-1)H_{N-1})\varepsilon-\frac{(N-1)^2}{N}d\varepsilon^\frac{N}{N-1}+o(\varepsilon^\frac{N}{N-1})+O(\varepsilon^2).
\end{align*}
Here, the error term is $O(\varepsilon^2)$ when $A\equiv1$.
\end{proof}

\subsection{Integral on the complementary annulus}
In this subsection, we deal with the integral for $L_\varepsilon\leq\ell\leq\log(1+\bar{R}_\varepsilon^{\frac{N}{N-1}})$. Define $v(\ell)=\varepsilon^{-1}+\eta_\varepsilon(r(\ell))$. By monotonicity, there exists an inverse function $\ell(v)$. And set $\bar{Q}_\varepsilon(v)\coloneqq Q_\varepsilon(r(\ell(v)))$, we have \[
\frac{\md v}{\md\ell}=\frac{\md }{\md\ell}\eta_\varepsilon(r(\ell))=-\frac{N-1}{x(\ell)}Q_\varepsilon^{\frac{1}{N-1}}(r(\ell))
,\quad \frac{\md \ell}{\md v}=-\frac{x(\ell)}{N-1}\bar{Q}_\varepsilon^{-\frac{1}{N-1}}(v) .\]
By a change of variable, we have
\begin{align}\label{ext:def of outer part}
     M_{\rm out}:=\int_{L_\varepsilon}^{\log(1+\bar{R}_\varepsilon^{\frac{N}{N-1}})}(1+\varepsilon\eta_\varepsilon)\frac{\md Q_\varepsilon(r)}{\md\ell}\md \ell=\int_{v(L_\varepsilon)}^0\varepsilon v\frac{\md \bar{Q}_\varepsilon}{\md v}\md v.
\end{align}
In addition, the derivative is
\begin{align*}
    \frac{\md \bar{Q}_\varepsilon}{\md v}=\frac{\md {Q}_\varepsilon(r)}{\md \ell}\frac{\md \ell}{\md v}&=\frac{(N-1)r^N}{x}F_\mu(\eta_\varepsilon)\cdot\frac{-x}{N-1}\bar{Q}_\varepsilon^{-\frac{1}{N-1}}(v)\\
    &=-\bar{Q}_\varepsilon^{-\frac{1}{N-1}}(v)\frac{A(\mu^{-\frac{1}{N-1}}v)}{A(\mu)}(\varepsilon v)^\theta\exp\left\{\log(r^N)-\varepsilon^{-1}+\varepsilon^{\frac{1}{N-1}}v^{\frac{N}{N-1}}\right\}.
\end{align*}
Notice that
\begin{align}
    \frac{\md }{\md v}\log (r^N)&=\frac{1}{r^N}\frac{\md (r^N)}{\md \ell}\frac{\md \ell}{\md v}=-\bar{Q}_\varepsilon^{\frac{-1}{N-1}}(v),\\
    \log(r^N(\ell(v)))&\leq \log r^N(L_\varepsilon)+Q_\varepsilon^{-\frac{1}{N-1}}(r(L_\varepsilon))\cdot(v(L_\varepsilon)-v).\label{eq:tvbound}
\end{align}
For this upper bound, 
by~\eqref{ext:compare} and~\eqref{ext:flux}, we have
\begin{equation}\label{ext:intercept}
 \begin{aligned}
 &v(L_\varepsilon)=\varepsilon^{-1}-\log(r^N(L_\varepsilon))+o(1),
       \qquad Q_\varepsilon^{-\frac{1}{N-1}}(r(L_\varepsilon))=1-\frac{p_\theta}{N-1}\varepsilon+o(\varepsilon).
 \end{aligned}
\end{equation}

\begin{lemma}\label{ext:outer}
For $M_{\rm out}$ defined by~\eqref{ext:def of outer part}, as $\mu\to+\infty$, we have
\begin{equation}\label{ext:outermass}
 M_{\rm out}=\varepsilon^{\theta+1}\left[
  e^{-\frac{p_\theta}{N-1}}\int_0^\infty A(\mu^{-\frac{1}{N-1}}v)v^{\theta+1}e^{-v}\md v+o(1)\right].
\end{equation}
\end{lemma}

\begin{proof}
By \eqref{eq:tvbound} and~\eqref{ext:intercept}, we have
\begin{align*}
\begin{aligned}
\log r^N-\varepsilon^{-1}+\varepsilon^{\frac{1}{N-1}} v^{\frac{N}{N-1}}
&\le O(1)-v\left[1-(\varepsilon v)^{\frac{1}{N-1}}\right],\\
 -\frac{\md \bar{Q}_\varepsilon}{\md v}&\le C(\varepsilon v)^\theta
\exp\left\{-v\left[1-(\varepsilon v)^\frac{1}{N-1}\right]\right\}.
\end{aligned}
\end{align*}
With $c_0=1-2^{-\frac{1}{N-1}}>0$, this yields
\begin{equation}\label{ext:tailbounds}
  -\frac{\md \bar{Q}_\varepsilon}{\md v}\leq
 \begin{cases}
 C\varepsilon^\theta v^\theta \exp\{-c_0 v\},&0<v\leq(2\varepsilon)^{-1},\\
 C \exp\{-\frac{\varepsilon^{-1}-v}{2(N-1)}\},&(2\varepsilon)^{-1}\leq v\leq v(L_\varepsilon) .
 \end{cases}
\end{equation}
By~\eqref{ext:intercept}, we have $\varepsilon^{-1}-v(L_\varepsilon
)=K\log(1/\varepsilon)+o(1)$. 
Recall that we choose $K>0$ such that $\frac{K}{2(N-1)}>\theta+\frac{N}{N-1}+4$. Hence,
\begin{align*}
\int_0^{v(L_\varepsilon)}-(1+v)\frac{\md \bar{Q}_\varepsilon}{\md v}\md v=O(\varepsilon^\theta)+O(\varepsilon^{\frac{K}{2(N-1)}-1})=O(\varepsilon^\theta).
\end{align*}
It follows that
\begin{align*}
0\le \bar{Q}_\varepsilon(v)-\bar{Q}_\varepsilon(v(L_\varepsilon))
\le C\varepsilon^\theta.
\end{align*}
Since $\bar{Q}_\varepsilon(v)\geq\bar{Q}_\varepsilon(v(L_\varepsilon))>1/2$, by~\eqref{eq:tvbound} and \eqref{ext:tailbounds}, we have
\begin{align*}
 0&\leq  \log r^N(L_\varepsilon)-\log r^N(\ell(v))+Q_\varepsilon^{-\frac{1}{N-1}}(r(L_\varepsilon))\cdot(v(L_\varepsilon)-v)\\&=
\int_v^{v(L_\varepsilon)}\left(Q_\varepsilon^{-\frac{1}{N-1}}(r(L_\varepsilon))-\bar{Q}_\varepsilon^{-\frac{1}{N-1}}(w)\right)\md w\\
 &\leq C\int_0^{v(L_\varepsilon)}\left(\bar{Q}_\varepsilon(w)-Q_\varepsilon(r(L_\varepsilon))\right)\md w\\
 &=C\int_0^{v(L_\varepsilon)}\int_w^{v(L_\varepsilon)}-\frac{\md\bar{Q}_\varepsilon}{\md v}(s)\md s\md w \\
 &=C\int_0^{v(L_\varepsilon)}-s\frac{\md\bar{Q}_\varepsilon}{\md v}(s)\md s=O(\varepsilon^\theta).
\end{align*}
Now we can estimate $M_{\rm out}=\int_{v(L_\varepsilon)}^0\varepsilon v\frac{\md \bar{Q}_\varepsilon}{\md v}\md v$. when $v>(2\varepsilon)^{-1}$, we have
\[\int^{v(L_\varepsilon)}_v-\varepsilon v\frac{\md \bar{Q}_\varepsilon}{\md v}\md v=O\left(\varepsilon^{\frac{K}{2(N-1)}}\right)=o\left(\varepsilon^{\theta+1}\right).\]
For each $0<v\leq v_*\coloneqq\min\{(2\varepsilon)^{-1},v(L_\varepsilon)\}$, we write $-\varepsilon v\frac{\md \bar{Q}_\varepsilon}{\md v}=\varepsilon^{\theta+1}A(\mu^{-\frac{1}{N-1}}v)\mathcal{H}_\mu(v)$. As $\mu\to+\infty$, we have
\[
\bar{Q}_\varepsilon(v)\to1,\quad\log(r^N)-\varepsilon^{-1}\to -\frac{p_\theta}{N-1}-v,\quad  A(\mu)\to1.
\]
Hence $\mathcal{H}_\mu(v)\to e^{-\frac{p_\theta}{N-1}}v^{\theta+1}e^{-v}$. Furthermore, we find the following dominating function:
\begin{align*}
\mathcal{H}_\mu(v)=&\frac{\bar{Q}_\varepsilon(v)^{-{\frac{1}{N-1}}}}{A(\mu)}v^{\theta+1}
\exp\left\{\log (r^N)-\varepsilon^{-1}+\varepsilon^{\frac{1}{N-1}} v^{\frac{N}{N-1}}\right\}\\
=&\frac{\varepsilon^{-\theta}v}{A(\mu^{-\frac{1}{N-1}}v)}\left(-\frac{\md \bar{Q}_\varepsilon(v)}{\md v}\right)
\le Cv^{\theta+1}e^{-c_0v}\in L^1(0,\infty).
\end{align*}
By the Dominated Convergence Theorem, we obtain:
\begin{align*}
&\left|\int_0^\infty A(\mu^{-\frac{1}{N-1}}v)
\left[\mathcal H_\mu(v)\mathbf{1}_{[0,v_*]}-e^{-\frac{p_\theta}{N-1}}v^{\theta+1}e^{-v}\right]\,dv\right|\\
\le& \|A\|_\infty
\left\|\mathcal H_\mu\mathbf{1}_{[0,v_*]}-e^{-\frac{p_\theta}{N-1}}v^{\theta+1}e^{-v}\right\|_{L^1}
=o(1).
\end{align*}
 This proves~\eqref{ext:outermass}.
\end{proof}

\begin{proof}[Proof of Theorems~\ref{ext:pert} and~\ref{ext:power}]
First, for Theorem~\ref{ext:pert}, choose $\theta=\frac 1 {N-1}$. Then we have $p_\theta=(N-1)H_{N-1}$ and $\theta+1=\frac{N}{N-1}$, so the first-order term in~\eqref{ext:innerexp} vanishes. Adding~\eqref{ext:innerexp} and~\eqref{ext:outermass} gives~\eqref{ext:exp}.

Next, for Theorem~\ref{ext:power}, let $\theta=N-1$ and $A\equiv1$. Then \[p_\theta-(N-1)H_{N-1}=-(N-1)(N-2).\] By Lemma~\ref{ext:inner}, the inner error is $O(\varepsilon^2)$, and $M_{\rm out}=O(\varepsilon^N)$. Thus~\eqref{ext:energy} reduces to~\eqref{ext:67}.
Moreover, at $v=0$, by Lemma~\ref{ext:outer} and~\eqref{ext:intercept}, we obtain
\[
 \lambda A(\mu)\mu^{\theta+1}
 =N^N e^{\log \bar{R}_\varepsilon^N-\varepsilon^{-1}}\to N^N e^{-\frac{p_\theta}{N-1}},
 \qquad -\mu^{\frac{1}{N-1}} u'(1)=N \bar{Q}^{\frac{1}{N-1}}_\varepsilon(0)\to N .
\]
\end{proof}

\subsection{Attainment and energy thresholds for perturbed functionals}

In this subsection, we define $h(t)=A(t)-1$ be continuous on $(0,\infty)$. Then $h(t)\to0$ as $t\to\infty$. For an even function $g\in C^1(\RR)$, define
\[
\F_g(u):=\int_{\B}\left[(1+g(u))e^{|u|^{\frac{N}{N-1}}}-1\right]\md x .
\]
When $\theta=\frac{1}{N-1}$, the functional is related to~\eqref{ext:pde} through \[h(t)=g(t)+\frac{(N-1)g'(t)}{(Nt^\frac{1}{N-1}) }\qquad\text{for } t>0.\] Conversely, given $h$ and any $g_0>-1$, define $g$ on $[0,\infty)$ by
\begin{equation}\label{ext:g}
 g(t):=e^{-t^{\frac{N}{N-1}}}\left[g_0+\frac{N}{N-1}\int_0^t s^{\frac{1}{N-1}} h(s)e^{s^{\frac{N}{N-1}}}\md s\right].
\end{equation}
Indeed, $g'(t)\to0$ at zero and $g$ extends evenly as a $C^1$ function. Replacing $h$ by $A$ and $g_0$ by $1+g_0$ in the bracket produces $1+g(t)$, so $\min(1+g_0,c)\leq1+g\leq\max(1+g_0,C)$.Using $h(t)\to0$, we have $g(t)\to0$ as $t\to\infty$. With~\eqref{eq:localexp} and Vitali's theorem, $\F_g\in C^1(W_0^{1,N}(\B))$. Its positive constrained critical points on $\mathcal M_\Lambda$ are exactly the positive solutions of~\eqref{ext:pde} with $\theta=\frac{1}{N-1}$ and $\En(u)=\Lambda$.

\begin{corollary}\label{ext:attain}
Suppose that $A$ satisfies the assumptions of Theorem~\ref{ext:pert} with $d=0$ and is continuous on $(0,\infty)$. For $g$ defined by~\eqref{ext:g}, the supremum of $\F_g$ on $\{\En(u)\leq\Lambda_N\}$ is attained.

If $A$ is also locally Lipschitz on $(0,\infty)$, there exists $\Lambda^\ddagger(A)>\Lambda_N$ such that there is at least one positive critical point for every $\Lambda\in(0,\Lambda_N]\cup\{\Lambda^\ddagger(A)\}$, at least two distinct positive critical points for every $\Lambda\in(\Lambda_N,\Lambda^\ddagger(A))$, and no positive critical point for every $\Lambda>\Lambda^\ddagger(A)$.
\end{corollary}

\begin{proof}
Take $0<\Lambda_j\uparrow\Lambda_N$. By~\eqref{eq:moser}, the functions $e^{|u|^{\frac{N}{N-1}}}$ are bounded in $L^{1+\delta_j}$ for some $\delta_j>0$ on $\{\En(u)\leq\Lambda_j\}$. The direct method and Schwarz rearrangement give a nonnegative radial maximizer $u_j$. Hence $u_j\neq0$ and $\En(u_j)=\Lambda_j$. Its variational equation and the strong maximum principle give $u_j>0$.

Notice that the center heights $u_j(0)$ are bounded. Otherwise, some subsequence would satisfy $\|u_j\|_\infty=u_j(0)\to\infty$, and Theorem~\ref{ext:pert} would give $\En(u_j)>\Lambda_N$ for large $j$. Along a weakly and almost everywhere convergent subsequence with limit $u_0$, dominated convergence gives $\F_g(u_j)\to\F_g(u_0)$. For each $u$ with $\En(u)\leq\Lambda_N$, the energy of function $(\Lambda_j/\Lambda_N)^{1/N}u$ is at most $\Lambda_j$. Thus
\[ 
\F_g\left((\Lambda_j/\Lambda_N)^{1/N}u\right)\leq \F_g(u_j),\qquad \F_g(u)\leq \F_g(u_0).
\]
Thus the weak limit $u_0$ attains the critical supremum.

For the threshold, suppose that $A$ is locally Lipschitz on $(0,\infty)$. Repeating the proof of Proposition~\ref{prop:shoot}, we can conclude that the solution $(\lambda_\mu,U_\mu)$ is uniquely determined by its initial value and depends continuously on it.
For $\mu\to^0+$,
 Let $V_\mu$ be the positive shooting solution of
 \[
-\Delta_N V_\mu=A(V_\mu)V_\mu^{\frac{1}{N-1}}e^{V_\mu^{\frac{N}{N-1}}}\quad\text{in }B_{\tau_\mu}(0),\qquad V_\mu(0)=\mu,\qquad V_\mu(\tau_\mu)=0.
 \]
Define $Y_\mu(s)=\mu^{-1}V_\mu(\mu^{\frac{N-1}{N}-\frac{1}{N(N-1)}}s)$ with first zero $s_\mu$. Then
\[
-\Delta_N Y_\mu=A(\mu Y_\mu)Y_\mu^{\frac{1}{N-1}}e^{(\mu Y_\mu)^{\frac{N}{N-1}}}\quad\text{in }B_{s_\mu}(0),\qquad Y_\mu(0)=1,\qquad Y_\mu(s_\mu)=0.
\]
It follows that
\begin{align*}
s^{N-1}(-Y_\mu'(s))^{N-1}
&=\int_0^s t^{N-1} A(\mu Y_\mu(t))Y_\mu(t)^\frac{1}{N-1} e^{(\mu Y_\mu(t))^\frac{N}{N-1}}\,dt
\le Cs^N,\\
|Y'_\mu(s)|&\leq Cs^{\frac{1}{N-1}}\qquad\text{for }0<s<s_\mu.
\end{align*}
By integration, we have \(Y_\mu(s)\ge1-Cs^{\frac{N}{N-1}}\). Hence, there exists some small $s_0<s_\mu$, which is independent of $\mu$, such that $Y_\mu(s)>1/2$. Then we have
\[
0<c_0\leq s_0^{N-1}(-Y_\mu'(s_0))^{N-1}\leq s^{N-1}(-Y_\mu'(s))^{N-1}\quad\text{for }s_0\leq s\leq s_\mu.
\]
Thus \(
-Y'_\mu(s)\ge{c_0^{\frac{1}{N-1}}}/{s}
\) and \(c_0^{\frac{1}{N-1}}\log(s_\mu/s_0)\le Y_\mu(s_0)\le1\) by integration. So $s_\mu$ is uniformly bounded and the Dirichlet energy of $Y_\mu$ is uniformly bounded.
 By dilation invariance, $\En(U_\mu)=O(\mu^N)$ as $\mu\to0^+$.

For $\mu\to\infty$, Theorem~\ref{ext:pert} gives $\En(U_\mu)\to\Lambda_N$ from above. The continuous energy curve therefore attains a maximum $\Lambda^\ddagger(A)>\Lambda_N$ at a finite height. The intermediate value theorem on the two sides of a maximizing height gives the asserted existence and multiplicity, as in the proof of Theorem~\ref{th:energy}. The shooting parametrization exhausts the positive solutions, so there are no positive critical points above the maximum.
\end{proof}

\section*{Declarations}
\noindent\textbf{Conflict of interest}
The authors declare that they have no known competing financial interests or personal relationships that could have appeared to influence the work reported in this paper.
\medskip

\noindent\textbf{Data availability.}
No data were used for the research described in this article.
\medskip

\noindent\textbf{Use of artificial intelligence.}
During research discussions and preparation of the manuscript, generative artificial intelligence was used to assist with literature searches and reference checks, discussion and elaboration of mathematical arguments, language revision, and \LaTeX{} typesetting. The authors assume full responsibility for the mathematical validity, accuracy, and integrity of the proofs presented in the manuscript.

{

}

\end{document}